\documentclass[11pt,a4paper]{article}
\usepackage[T1]{fontenc}
\usepackage{newtxtext}
\usepackage{amsmath,amsthm}
\usepackage{newtxmath}
\usepackage[margin=30mm,top=27mm,bottom=28mm,headheight=14pt,headsep=14pt]{geometry}
\usepackage{microtype,booktabs,enumitem,fancyhdr,needspace}
\usepackage[numbers,sort&compress]{natbib}
\usepackage[colorlinks=true,citecolor=black,linkcolor=black,urlcolor=black,
 pdfauthor={Giuseppe C. Calafiore},
 pdftitle={Foundations and Limits of Risk Guarantees for Scenario Decisions}]{hyperref}
\usepackage[capitalize,noabbrev]{cleveref}
\setlist[enumerate]{label=\textup{(\roman*)},topsep=3pt,itemsep=3pt,leftmargin=2em}
\newtheorem{theorem}{Theorem}
\newtheorem{proposition}{Proposition}
\newtheorem{corollary}{Corollary}

\newtheorem{apptheorem}{Theorem}[section]
\crefname{apptheorem}{Theorem}{Theorems}
\theoremstyle{definition}
\newtheorem{example}{Example}
\newtheorem{definition}{Definition}
\theoremstyle{plain}
\crefname{example}{Example}{Examples}
\newcommand{\keepstatement}{\interlinepenalty=10000\predisplaypenalty=10000\postdisplaypenalty=10000}
\AddToHook{env/theorem/begin}{\keepstatement}
\AddToHook{env/proposition/begin}{\keepstatement}
\AddToHook{env/corollary/begin}{\keepstatement}
\AddToHook{env/lemma/begin}{\keepstatement}
\AddToHook{env/apptheorem/begin}{\keepstatement}
\newcommand{\R}{\mathbb R}
\newcommand{\Pp}{\mathbb P}
\newcommand{\Ee}{\mathbb E}
\newcommand{\eps}{\epsilon}
\newcommand{\ind}{\mathbf 1}
\newcommand{\mplin}{\mathrm{lin}}

\newcommand{\mpex}{\mathrm{ex}}
\newcommand{\calH}{\mathcal H}
\newcommand{\appref}[1]{Appendix~\ref{#1}}
\newcommand{\arxiv}[1]{\href{https://arxiv.org/abs/#1}{arXiv:#1}}
\newcommand{\cB}{\mathcal B}
\newcommand{\cW}{\mathcal W}
\newcommand{\cZ}{\mathcal Z}

\title{\bfseries\LARGE
Foundations and Limits of Risk Guarantees \\[2pt]
for Scenario Decisions}

\author{Giuseppe C. Calafiore\thanks{Department of Electronics and Telecommunications,
Politecnico di Torino, Corso Duca degli Abruzzi 24, 10129 Torino, Italy.
Corresponding author. \href{https://orcid.org/0000-0002-6428-5653}{ORCID 0000-0002-6428-5653}. E-mail \href{mailto:giuseppe.calafiore@polito.it}{giuseppe.calafiore@polito.it}.}}
\date{}
\begin{document}
\maketitle
\vspace{-2.2em}
\begin{abstract}
In this paper, we study the risk of decisions computed from $N$ independent observations, that is, the probability that the decision rejects a fresh observation. Scenario programs, convex hulls and conformal thresholds computed on calibration data share a common structure: a small subcollection of the observations, which we call a ``boundary,'' may suffice to determine the decision, and several boundaries may determine the same decision. We consider decision rules whose families of boundaries have the structure of LP-type problems. For these rules, we determine the exact worst-case probability that a boundary of at most $k$ observations exists and, at the same time, the risk exceeds a prescribed level; this probability is a binomial tail with one more term than the classical scenario bound, and it can be approached arbitrarily closely by strictly feasible linear programs. We show, instead, that this bound fails without the LP-type structure, even when the boundary is unique. When $k$ observations are known in advance to suffice, we show, answering a question of Garatti and Campi, that the classical bound with $k$ in place of the number of variables may fail, and that the fraction of the additional binomial term that must be retained is governed by the Tur\'an density of a hypergraph simplex. We also show that every such rule can be represented by a linear program, that a bound on the expected boundary size only yields a decay of order $1/N$, and we derive risk bounds for scenario designs with discarded constraints.
\end{abstract}


\section{Introduction}\label{sec:intro}
In this paper, we deal with some fundamental questions about the generalization capabilities of decisions computed on the basis of a finite number of independent observations. 
Generalization is here
intended in the sense of the risk of failure of the computed decision on a fresh observation. 
 In the scenario approach \cite{CC05,CC06,CG08,Cal10}, this risk can be assessed without any additional test or validation sample. The key reason is that, for decisions of the scenario type, only a few of the observations determine the decision, while the remaining ones act as witnesses of its validity, and hence as implicit validation samples. The difficulty, however, is that which observations matter may itself depend on the entire sample and, moreover, that several different subcollections may determine the same decision. Split conformal prediction \cite{VGS}, instead, reserves a separate calibration sample; the computation of the threshold on this sample, however, is itself a decision of  the type of interest here, in which the calibration scores play the role of the observations (\cref{ex:conformal} and \cite{CalA}).

To make the question concrete, suppose that, after computing a decision on $N$ observations, we find $k$ of them that suffice, in the sense that the decision computed from these $k$ observations alone accepts all the observations left out. What can we infer about the risk of the decision based on all $N$ observations? The selection of the $k$ observations may depend on the entire sample. Even if we know in advance that $k$ observations always suffice, which happens, for instance, in convex scenario programs with $k$ variables, the answer depends on whether the minimal subcollection having this property is unique.

We call a subcollection with the above property \emph{successful}, and an inclusion-minimal successful subcollection a \emph{boundary}. The term is adopted from \cite{CalB}, where a single boundary is considered; in a scenario program, a boundary is a minimal set of constraints that determines the solution. We denote by $V_N$ the risk of the decision based on $N$ observations and by $s_N$ the size of a smallest boundary; the formal definitions are given in \cref{sec:family}. Classical scenario theory bounds the tail of $V_N$ when the boundary is unique and its size is bounded in advance \cite{CC05,CG08,CalB}. \emph{We here study the problem without these two assumptions.}

\subsection{Main results}\label{sec:information}

For $0<\eps<1$, let
\begin{equation}\label{eq:bin}
 b_{N,j}(\eps)=\binom Nj\eps^j(1-\eps)^{N-j},\qquad
 B_{N,k}(\eps)=\sum_{j=0}^{k-1} b_{N,j}(\eps),\quad 1\le k\le N+1.
\end{equation}
For $1\le k\le N$ the sum $B_{N,k}(\eps)$ is the upper tail at $\eps$ of the $\mathrm{Beta}(k,N-k+1)$ law, that is, the probability that a beta random variable with parameters $k$ and $N-k+1$ exceeds $\eps$. We set $B_{N,0}=0$ and use the continuous extensions at the endpoints.

Our sharp results concern decision rules that we call \emph{ordered}. Roughly speaking, the subcollections of any given sample can be ranked in such a way that adding observations never decreases the rank, and increases it if and only if the current decision rejects at least one of the added observations. In the language of computational geometry, these are LP-type problems \cite{MSW,GMRS}, and their boundaries are the bases of the sample. All the examples mentioned above (scenario programs with ties resolved in a fixed order, convex hulls, bounding boxes and conformal thresholds on calibration data) are ordered.

We wish to know how likely it is that a successful subcollection of size $k$ exists and, at the same time, the risk exceeds $\eps$. For ordered rules we prove that
\begin{equation}\label{eq:preview}
 \sup\,\Pp\{s_N\le k,\ V_N>\eps\}=B_{N,k+1}(\eps),\qquad 0\le k<N ,
\end{equation}
where the supremum is taken over all ordered rules and sampling laws, and can be approached arbitrarily closely by strictly feasible linear programs (\cref{thm:rank}). If we certify $V_N\le\eps$ whenever $s_N\le k$, the joint probability on the left of \eqref{eq:preview} measures the chance, over all samples, of issuing an erroneous certificate \cite{GC23}. More generally, we may prescribe the risk level as a nondecreasing function of the observed size $s_N$, and we determine the exact worst-case probability of an erroneous certificate for any such function. In the comparison of \cref{sec:poly}, the resulting certificates require between $7\%$ and $14\%$ fewer observations than the polynomial bound of \cite{GC25}.

The ordering assumption cannot be dropped. We call a rule \emph{projective} if enlarging a successful subcollection preserves success and if the boundaries of a successful sublist are the original boundaries that it contains. Projective rules are precisely those whose violation structure forms a violator space \cite{GMRS}, whereas ordered rules correspond to acyclic violator spaces. We show by a cyclic example that \eqref{eq:preview} fails for projective rules, even when every sample has a unique boundary (\cref{prop:separate}). Acyclicity is thus the dividing line for the sharp bound.

Suppose next that, for the same class of ordered rules, we know \emph{before} drawing the sample that $s_n\le k$ almost surely at every sample size. Let $M_{N,k}(\eps)$ denote the largest possible value of $\Pp\{V_N>\eps\}$ in this case, in the sense of a supremum. We show that, for $N\ge k\ge2$,
\begin{equation}\label{eq:previewGrow}
 B_{N,k}(\eps)+\pi_k b_{N,k}(\eps)
 \ \le\ M_{N,k}(\eps)\ \le\ B_{N,k+1}(\eps).
\end{equation}
Here, $\pi_k$ is the Tur\'an density of the $k$-dimensional simplex, defined in \cref{sec:embed}, which satisfies $1/2\le\pi_k<1$, equals $1/2$ for $k=2$, and tends to one as $k$ increases. Hence, at least half of the additional binomial term $b_{N,k}(\eps)$ must be retained, and almost all of it for large $k$. If, in addition, the boundary is unique, the last term of $B_{N,k+1}(\eps)$ can be omitted, which gives the classical bound $B_{N,k}(\eps)$ \cite{CalB,GC25}. The price of non-uniqueness in sample size is small (\cref{sec:growing}), so that $B_{N,k+1}(\eps)$ is a safe and nearly tight default when uniqueness cannot be guaranteed.

We further show that, on any finite list, every ordered rule can be represented by a strictly feasible linear program, so that any improvement of \eqref{eq:previewGrow} valid for linear programs of arbitrary dimension carries over to all ordered rules (\cref{thm:rep}). If only the expected boundary size is bounded, the probability of a large risk may decay as slowly as $1/N$ (\cref{thm:mean}). Finally, we apply the theory to scenario programs with discarded constraints, both when the discards are chosen optimally and when they are selected sequentially (\cref{sec:bridge}).

\subsection{Relation to earlier work}

\noindent\emph{The observed boundary size.}
In the \emph{wait-and-judge} approach \cite{CG18,GC22} one counts the support constraints, which, under nondegeneracy, form the unique boundary. The use of a support subsample of possibly non-unique choice for nonconvex decisions was introduced in \cite{CGR18}. Garatti and Campi \cite{GC25} allow for several support lists and use the size of a smallest one. They assume \emph{consistency} (\cref{def:consistent}), under which a subcollection is successful if and only if it reproduces the decision, so that their complexity coincides with $s_N$.

Under consistency, Garatti and Campi give a polynomial upper bound on the probability that the risk exceeds a prescribed function of $s_N$. Under ordering, we obtain the sharp bound for any nondecreasing choice of the risk levels (\cref{thm:rank}). Neither assumption (consistency or ordering) implies the other (\cref{sec:poly}), but the scenario programs of \cref{ex:scenario} satisfy both, and our bound remains sharp even within this class.

The polynomial bound is sharp, however, for the confidence curve of \cite{GC25}, constructed for a prescribed confidence level $1-\beta$. Paccagnan and Tirlea \cite{PT} proved sharpness for the probability that adding a new observation to the compressed sample changes the subcollection selected by the compression rule \cite{HK,CG23}. The selected subcollection may change even when the decision remains the same and accepts the new observation; hence, sharpness for the probability of a change does not imply sharpness for the risk of the decision. We show that the probability that $V_N$ exceeds the prescribed confidence curve can be made arbitrarily close to $\beta$, even for strictly feasible linear programs with a unique optimizer (\cref{sec:poly}).

The classical sample compression bound \cite{FW} controls the same joint event by $\sum_{j\le k}\binom Nj(1-\eps)^{N-j}$, which is much larger than $B_{N,k+1}(\eps)$. For proper learners, Bousquet et al.\ \cite{BHMZ} showed that a Helly-type number alone does not determine the optimal rate; our negative answer to the question of \cite[Remark~2]{GC25} is of the same nature.

\smallskip
\noindent\emph{Further results.}
For convex scenario programs in $d$ variables, Zhang and Yang \cite{ZY} proved that the classical bound $B_{N,d}(\eps)$ holds even when the feasible set has empty interior. They assume a unique optimizer of finite cost for every finite sample, including the empty one, with measurable optimizer maps and a jointly measurable violation indicator. The question in \cite[Remark~2]{GC25} concerns replacing $d$ by a bound on $s_n$ when the feasible sets have nonempty interior. Mean-risk bounds are given in \cite{Cal09,CalA}, optimal removal in LP-type problems is studied in \cite{Ga15}, and sequential removals in \cite{RPM,RMP}.

\smallskip
\noindent\emph{Organization and notation.}
The paper is organized as follows. In \cref{sec:family} we introduce decision rules, boundaries, projective and ordered rules, and we discuss five motivating examples. \Cref{sec:level} contains the sharp bound at the observed complexity and its comparison with the polynomial bound. In \cref{sec:embed} we study a uniform bound on the boundary size and the representation of ordered rules by linear programs. \Cref{sec:deletion} deals with a bound on the expected boundary size, and \cref{sec:bridge} with scenario programs with discarded constraints. Conclusions are drawn in \cref{sec:end}, and the proofs are collected in the appendices.
We write $[n]=\{1,\ldots,n\}$, $[0]=\varnothing$, and $\binom nj=0$ when $j\notin\{0,\ldots,n\}$. The law of one observation is $P$, whereas $\Pp$ and $\Ee$ refer to the whole sample and to any auxiliary randomization. The binomial terms $b_{N,j}$ and tails $B_{N,k}$ are defined in \eqref{eq:bin}, and $q_n(u)=\Pp\{V_n>u\}$ denotes the tail of the risk at sample size $n$. All tests and random variables are assumed measurable.

\section{Decision rules and families of boundaries}\label{sec:family}

In this section we introduce decision rules and boundaries, the two structural properties used in the sequel, projectivity and ordering, and a few motivating examples. Every ordered rule is projective (\cref{sec:order}), whereas the converse fails (\cref{prop:separate}).

\subsection{Decisions, risk and boundaries}\label{sec:setup}

Let $(\cZ,\mathcal A)$ be the observation space. We call any finite sequence $T=(z_1,\ldots,z_n)$ of observations in $\cZ$ a \emph{list}. Repetitions are allowed and the order may matter. A \emph{sample} $S_n=(Z_1,\ldots,Z_n)$ is a random list of independent observations with common law $P$.

\begin{definition}[Decision rule and risk]\label{def:decision}
A \emph{decision} is an element $x$ of a set $X$. With each $x$ we associate an \emph{acceptance set} $A(x)\in\mathcal A$. We say that $x$ \emph{accepts} $z$ if $z\in A(x)$, and \emph{rejects} it otherwise. A \emph{decision rule} is a family of maps $x_n:\cZ^n\to X$, $n\ge0$, including a decision on the empty list. For $T=(z_1,\ldots,z_n)$ we write $x(T)=x_n(T)$ and put
\begin{equation}\label{eq:riskdef}
 \Gamma(T)=A(x(T)),\qquad V(T)=P\{\cZ\setminus\Gamma(T)\},\qquad V_n=V(S_n).
\end{equation}
We require $\ind_{\{z\in\Gamma(T)\}}$ to be jointly measurable in $(T,z)$ for each $n$.
\end{definition}

The \emph{risk} $V_n$ is the conditional probability, given $S_n$, of rejecting a new independent observation of law $P$. In \cite{CalB} the rule is specified by $\Gamma$ alone; we here also specify $x(T)$, since different decisions may have the same acceptance set.

We denote by $T_I$ the sublist indexed by $I\subseteq[n]$, in its original order. We keep the original indices to identify the observations, counting equal observations at distinct indices separately; the rule, however, sees only the sublist, without the original indices.

\begin{definition}[Success and boundaries]\label{def:boundary}
A set $I\subseteq[n]$ is \emph{successful} in $T$ if $x(T_I)$ accepts all the observations left out. Thus the family of successful sets is
\[
 \cW(T)=\{I\subseteq[n]: z_i\in\Gamma(T_I)\ \text{for every }i\in[n]\setminus I\}.
\]
A \emph{boundary} is an inclusion-minimal member of $\cW(T)$. We denote the family of boundaries by $\cB(T)$ and call $s(T)=\min_{B\in\cB(T)}|B|$ the \emph{support complexity}. We write $s_n=s(S_n)$.
\end{definition}

Since $[n]$ is successful, a boundary always exists.

\paragraph{Standing conventions.}
For any fixed split of the sample, the two sublists, each in its original order, are independent samples of the respective sizes. In particular, for any fixed $I\subseteq[n]$ of cardinality $k$, the decision based on the corresponding sublist has the same distribution as the decision based on the first $k$ observations, even if the rule depends on the order in which the observations are presented. It is this distributional property that we exploit in the sequel, and we therefore need not assume that the decision rule is invariant under permutations. The assumptions that we make on finite lists may be imposed almost surely, simultaneously on all the (finitely many) sublists of each sample. Moreover, by independence and Fubini's theorem, for almost every realization of the original sample these assumptions continue to hold upon insertion of a fresh observation at any position, for $P$-almost every value of that observation.

\subsection{Examples of decision rules}\label{sec:examples}

\begin{example}[Scenario programs]\label{ex:scenario}
In the scenario approach \cite{CC05,CC06,CG08,Cal10}, given $T=(z_1,\ldots,z_n)$, we consider the optimization problem
\[
 \min_{x\in X}\ f(x)\qquad\text{subject to:}\quad g(x,z_i)\le0,\quad i=1,\ldots,n.
\]
We assume that a solution exists for every list $T$, including the empty one, and that ties are resolved by a fixed order of preference on $X$ under which every set of optimal solutions has a most preferred element (for instance, the lexicographic minimum over a compact optimal set). The decision is thus $x(T)=x^*$, and $x^*$ accepts $z$ when $g(x^*,z)\le0$.
A subcollection is successful if and only if it gives the same solution as the full sample. Indeed, if the solution obtained from the retained constraints satisfies also the remaining ones, then it is feasible for the full problem, and its cost cannot exceed the optimal cost, since the subproblem has fewer constraints. Hence, it is optimal for the full problem, and it coincides with the full solution, since in both problems the same rule selects the most preferred among the optimal solutions. The converse is immediate. Without a fixed rule for breaking ties, instead, a subcollection may be successful and yet give a different optimal solution. Scenario programs may have several boundaries. For instance, if we minimize $x$ over $x\ge0$ subject to $x\ge z_i$, with $z_i\in\{0,1\}$, and the value one is observed twice, then either copy can be retained, and there are two boundaries.
\end{example}

\begin{example}[Boolean programs and finite catalogues]\label{ex:catalogue}
Let the set $X$ in \cref{ex:scenario} be finite, for instance $X\subseteq\{0,1\}^d$ as in Boolean programs, and let the costs $f(x)$, $x\in X$, be distinct. We call the points of $X$ \emph{designs}, and we say that an observation $z$ \emph{rules out} a design $x$ if $g(x,z)>0$. The scenario problem then selects the least costly design that is ruled out by no observation, and we assume that the most costly design is never ruled out, so that such a design exists. Since every design less costly than the selected one is ruled out by some observation, a subcollection is successful if and only if it rules out all these designs; otherwise it selects one of them, which is ruled out by some omitted observation. The boundaries are hence the minimal such subcollections, and finding a smallest one is a set covering problem. Since an observation may rule out several designs, and a design may be ruled out by several observations, there are in general several boundaries, possibly of different sizes. For instance, if the designs $1,2,3$ are numbered in order of increasing cost, and the observations $z_1,z_2,z_3$ rule out $\{1\}$, $\{2\}$ and $\{1,2\}$, respectively, then design $3$ is selected and the boundaries are $\{3\}$ and $\{1,2\}$.
\end{example}

\begin{example}[Convex hull]\label{ex:hull}
Let the observations be points of $\R^m$, and let the decision be the convex hull of the observed points, which accepts a new point if the point lies in it. A subcollection is successful precisely when its hull contains all the omitted points, that is, when it contains every vertex of the hull of the full sample. The boundaries are hence the subcollections containing exactly one copy of each vertex. The boundary is unique if each vertex is observed once, as is the case almost surely for a distribution without atoms, whereas there are several boundaries if some vertex is observed repeatedly.
\end{example}

\begin{example}[Bounding box]\label{ex:box}
Let the observations be points of $\R^m$, and let the decision be the smallest box with sides parallel to the coordinate axes that contains the observed points; the box accepts a new point if the point lies in it. Here and in the preceding example, the empty sample gives the empty set. A subcollection is successful if and only if it contains, for each coordinate, a point attaining the smallest value and a point attaining the largest value of that coordinate. Hence, every sample has a boundary of at most $2m$ points. The boundary is unique if each of these $2m$ extreme values is attained by a single point, whereas ties may give rise to several boundaries.
\end{example}

\begin{example}[Conformal calibration]\label{ex:conformal}
In split conformal prediction \cite{VGS}, one computes nonnegative nonconformity scores on a set of calibration data, and includes in the prediction set the candidate values whose score does not exceed a threshold, given by an order statistic of the calibration scores. The calibration data are held out from the data used to fit the predictor, and only the computation of the threshold is considered here, so that the risk is the miscoverage probability conditional on the calibration sample. Accordingly, let the observations be nonnegative numbers, which we call scores, fix an integer $r\ge0$, and let the decision be a threshold equal to the $(r+1)$st largest score in the sample, or to zero if there are fewer than $r+1$ scores. A score is accepted if it does not exceed the threshold; thus, at most $r$ of the observed scores are rejected. If $n_+$ scores are positive, a boundary consists of the $\min\{n_+,r+1\}$ largest positive scores, with any choice among ties at the cutoff. The relation between conformal calibration and scenario optimization is studied in \cite{CalA}.
\end{example}

In \cref{ex:scenario}, we call a constraint a \emph{support constraint} if its removal changes the solution \cite{CC05}. Hence, the support constraints are the observations common to all the boundaries. It follows that the boundary is unique exactly when the support constraints alone determine the solution, which is the definition of a \emph{nondegenerate} problem \cite{CG18}. Although nondegeneracy is a classical assumption in scenario theory, it is not guaranteed in general: as the above examples show, several boundaries arise with discrete observations, as in Boolean and catalogue problems, and with degenerate optimal vertices of linear programs, whereas for convex hulls and boxes they arise only through ties.

\subsection{Projective families of boundaries}\label{sec:projective}

After computing the decision, we may look for a small successful subcollection, for instance by removing the observations one at a time, as long as the decision based on those that remain accepts all the observations removed. In order to use such information, we first extend the notion of projectivity in \cite{CalB} to a family of boundaries.

\begin{definition}[Projective rule]\label{def:proj}
A rule and its family of boundaries are called \emph{projective} if the following properties hold on every finite list $T$ of length $n$.
\begin{enumerate}
\item\label{proj:up} If $I$ is successful, so is every $J$ with $I\subseteq J\subseteq[n]$.
\item\label{proj:restrict} On a successful sublist the boundaries are the original boundaries which it contains,
\begin{equation}\label{eq:trace}
 I\in\cW(T)\quad\Longrightarrow\quad
 \cB(T_I)=\{A\in\cB(T):A\subseteq I\}.
\end{equation}
\end{enumerate}
\end{definition}

All the rules in Examples~\ref{ex:scenario}--\ref{ex:conformal} are projective, since they are ordered (\cref{sec:order}). Suppose that the rule is projective. By part~\ref{proj:up} of \cref{def:proj},
\begin{equation}\label{eq:B}
 I\in\cW(T)\quad\Longleftrightarrow\quad
 A\subseteq I\quad\text{for some }A\in\cB(T).
\end{equation}
For a \emph{single boundary}, \eqref{eq:B} and \eqref{eq:trace} reduce to the boundary equivalence and projectivity conditions of \cite{CalB}. If there are several boundaries, instead, \eqref{eq:B} fails for any one of them taken alone, and it is the whole family that determines success.

We next state, in our notation, the assumption made by Garatti and Campi \cite[Property~1]{GC25}.

\begin{definition}[Consistency]\label{def:consistent}
A rule is \emph{consistent} if, on every finite list $T$ of length $n$, the decision $x(T)$ is invariant under permutations of $T$ and, for every $I\subseteq[n]$,
\[
 I\in\cW(T)\quad\Longleftrightarrow\quad x(T_I)=x(T).
\]
\end{definition}

In words, a subcollection is successful if and only if it reproduces the decision. The scenario programs of \cref{ex:scenario} are consistent, whereas the conformal thresholds of \cref{ex:conformal} are not (\cref{sec:poly}). Consistency implies projectivity. Indeed, the decision is then invariant under permutations, and success is equivalent to recovering the full decision. Reinserting any part of the omitted observations thus preserves the decision, which proves~\ref{proj:up}. Moreover, if $I$ is successful in $T$, then, for $A\subseteq I$, success in $T_I$ and success in $T$ both amount to recovering this same decision, and taking the minimal such sets gives \eqref{eq:trace}. The boundaries are then the irreducible support lists of \cite{GC25}.

Two different counts arise naturally. In addition to $s(T)$, we use
\begin{equation}\label{eq:two}
 d(T)=\left|\bigcap_{A\in\cB(T)}A\right|,\qquad d_n=d(S_n).
\end{equation}
By \eqref{eq:B}, deleting observation $i$ leaves an unsuccessful sublist if and only if $i$ belongs to every boundary; thus $d(T)$ counts the observations that are individually indispensable. For instance, in the last instance of \cref{ex:catalogue}, $s(T)=1$ and $d(T)=0$. The difference can be arbitrarily large: if there are $m$ less costly designs, each ruled out by two observations, and each observation rules out just one of them, then $s(T)=m$ and $d(T)=0$.

Observe, however, that \emph{uniform} bounds on the two numbers are equivalent. Clearly, $d(T)\le s(T)$. Conversely, for any $A\in\cB(T)$, \eqref{eq:trace} gives $\cB(T_A)=\{A\}$, whence $d(T_A)=|A|$. If $d_n\le k$ almost surely at every size, we may apply this bound simultaneously to all the sublists and conclude that every boundary has size at most $k$.

\subsection{Consequences of projectivity for the risk}\label{sec:retention}

Suppose the rule is projective. Let $I$ be successful in $T$ and insert an observation $z$ anywhere in the list. If $T_I$ is successful in the enlarged list, so is $T$, by part~\ref{proj:up} of \cref{def:proj}. Conversely, if $T$ is successful, each of its boundaries persists by \eqref{eq:trace}; since $I$ contains one of them, $T_I$ is successful by \eqref{eq:B}. Thus $x(T_I)$ accepts $z$ if and only if $x(T)$ does. If projectivity holds on every list, we obtain $\Gamma(T_I)=\Gamma(T)$. Under the standing conventions, the two sets agree up to a set of $P$-measure zero, hence $V(T_I)=V(T)$ almost surely.

Choose an index uniformly from $[n]$, independently of $S_n$, and let $T$ be the list obtained by deleting the corresponding observation. Conditional on $S_n$, the probability that $T$ is successful is $1-d_n/n$. Conditional on $T$, it is $1-V(T)$, since the deleted observation is independent of $T$ and has law $P$. On the event of success $V(T)=V_n$. Computing the expectation of $f(V(T))$ times the indicator of success in these two ways and recalling that $T$ has the law of $S_{n-1}$, we obtain, for every bounded nonnegative Borel function $f$,
\begin{equation}\label{eq:didentity}
 \Ee\!\left[(1-d_n/n)f(V_n)\right]
 =\Ee[(1-V_{n-1})f(V_{n-1})].
\end{equation}
For $f=1$ we recover the sampling identity $\Ee V_{n-1}=\Ee d_n/n$.

For a projective rule with a single boundary of size at most $k$ almost surely at every $n\ge k$, \cite[Corollary~4.6]{CalB} gives
\begin{equation}\label{eq:classic}
 \Pp\{V_N>u\}\le B_{N,k}(u),\qquad N\ge k\ge1 ,
\end{equation}
with equality if the size is $k$ almost surely at every $n\ge k$ \cite[Corollary~4.5]{CalB}. The proofs of these corollaries apply also under the standing conventions of \cref{sec:setup}, since they use only the independence of the two sublists for each fixed split and the boundary identities on the finitely many sublists of each pooled sample.

\subsection{Ordered decision rules}\label{sec:order}

Suppose that, for every finite list of observations, we can associate a numerical value with each subcollection in such a way that adding observations can never decrease this value. Suppose, further, that the value remains unchanged if and only if the decision based on the original subcollection accepts all the added observations. We call a decision rule having this property \emph{ordered}. As a first example of such a value, the reader may think of the optimal cost of the minimization problem in \cref{ex:scenario}, provided that the optimizer is unique for every subcollection.

\begin{definition}[Ordered rule]\label{def:ordered}
A rule is \emph{ordered} if, on every finite list $T$ of length $n$, we can assign to the subsets $I$ of $[n]$ values $w_T(I)$ in a totally ordered set such that, for $I\subseteq J\subseteq[n]$,
\begin{equation}\label{eq:level}
 w_T(I)\le w_T(J),\qquad
 w_T(I)=w_T(J)\quad\Longleftrightarrow\quad I\in\cW(T_J).
\end{equation}
\end{definition}

The ranking may depend on the full list $T$, and we write $w(I)$ when $T$ is understood from context. Notice that the ranking concerns the subcollections, and is distinct from the order of arrival of the observations.

Every ordered rule is projective. Indeed, if $I$ is successful in $T$, then, by \eqref{eq:level}, $w(I)=w([n])$. For $I\subseteq J\subseteq[n]$ we have $w(I)\le w(J)\le w([n])$, which proves part~\ref{proj:up} of \cref{def:proj}. For $A\subseteq I$, success in $T_I$ and success in $T$ both amount to $w(A)=w(I)$, and taking the minimal such sets gives~\ref{proj:restrict}.

On a fixed list $T$ of length $H$, let
\[
 F(I)=\{i\in[H]\setminus I:z_i\notin\Gamma(T_I)\}
\]
be the indices of the omitted observations rejected by $x(T_I)$. For $I\subseteq J$, success of $I$ in $T_J$ amounts to $J\cap F(I)=\varnothing$. By \cref{sec:retention}, for any projective rule this implies $F(J)=F(I)$. This property, called \emph{locality}, together with $I\cap F(I)=\varnothing$, defines a \emph{violator space} \cite{GMRS}. Conversely, these properties imply both conditions of \cref{def:proj}, since success of $I$ in $T_J$ is then equivalent to $F(I)=F(J)$. Projective rules are thus precisely the rules that induce a violator space on every list.

In this notation, equality of the ranks in \eqref{eq:level} amounts to $J\cap F(I)=\varnothing$. The two conditions in \eqref{eq:level} imply the monotonicity and locality axioms of an \emph{LP-type problem} \cite{MSW,GMRS}, with a value defined on every sublist, and the induced violator space is then acyclic \cite[Proposition~13]{GMRS}. Conversely, on every finite list, a rule inducing an acyclic violator space admits a ranking as in \eqref{eq:level} \cite[Proposition~14]{GMRS}. In this terminology, the boundaries are the \emph{bases} of the full list, and the observations common to all of them are the \emph{extreme constraints} \cite[Lemma~5.1]{CLGS}, \cite[Fact~3.3(ii)]{GW}.
The separation between projective and ordered rules in \cref{prop:separate} is obtained by a cyclic violator space, which shows that acyclicity is the property responsible for the sharp bounds of \cref{sec:level}.

All the rules in Examples~\ref{ex:scenario}--\ref{ex:conformal} are in fact ordered. In \cref{ex:scenario,ex:catalogue}, rank the finitely many decisions $x(T_I)$ from best to worst, resolving ties in the prescribed order; in \cref{ex:catalogue} the cost of the selected design itself gives the ranking. Adding constraints cannot improve the decision and preserves it if and only if the decision satisfies all the added constraints. In particular,
\begin{equation}\label{eq:between}
 x(T_I)=x(T),\ \ I\subseteq J\subseteq[H]\quad\Longrightarrow\quad x(T_J)=x(T).
\end{equation}
The argument applies to any \emph{ordered optimization problem}, in which we select the most preferred feasible decision in a fixed total order, assuming that it exists on every list, including the empty one.

In \cref{ex:hull,ex:box}, rank the finitely many regions in any total order extending inclusion. The region can only grow, and it stays the same if and only if it contains all the added points. For the convex hull, $s(T)$ counts the distinct vertices and $d(T)$ those observed only once. For a distribution without atoms, \eqref{eq:didentity} with $f=1$ gives Efron's identity \cite{Efron}: the expected probability outside the hull of $n-1$ points equals the expected number of vertices of the hull of $n$ points divided by $n$. For any distribution, \eqref{eq:preview} bounds by $B_{N,k+1}(\eps)$ the probability that the hull has at most $k$ vertices and leaves out a probability mass larger than $\eps$.

In \cref{ex:conformal}, take for $w$ the sum of the $r+1$ largest scores, padding with zeros if necessary. The sum increases if and only if at least one new score exceeds the old threshold, although the threshold itself may stay unchanged in this case (\cref{sec:poly}).

An ordered rule may even depend on the order of arrival of the observations. For instance, on a list of zeros and ones, consider the rule that accepts every observation if a zero precedes a one somewhere in the list, and that accepts none otherwise. We take $w(I)=+\infty$ in the former case and $w(I)=|I|$ in the latter. Then \eqref{eq:level} holds, although the lists $(0,1)$ and $(1,0)$ give opposite decisions.

\section{A sharp risk bound at the observed complexity}\label{sec:level}

We wish to certify the risk on the basis of the size $s_N$ of a smallest boundary. If more observations are needed in order to determine the decision, we may be willing to tolerate a higher risk. Before sampling, we hence prescribe a risk level $u_j$ for each size $j\le L$, with $u_0\le\cdots\le u_L$. After sampling, if $s_N=j\le L$ we certify that the risk is at most $u_j$, whereas we issue no certificate if $s_N>L$. The certificate is erroneous if $s_N\le L$ and $V_N>u_{s_N}$.

We obtain the sharp bound on the probability of this event from a simple experiment. We draw $N$ points independently and uniformly from $(0,1)$ and count how many of them fall in each interval $(0,u_j]$. Let $U_{(1)}<\cdots<U_{(N)}$ denote these points in increasing order. Then, at most $j$ points fall in $(0,u_j]$ if and only if $U_{(j+1)}>u_j$.

\begin{theorem}[Risk at the observed complexity]\label{thm:rank}
Let $0\le L<N$ and $0<u_0\le\cdots\le u_L<1$. The supremum, over all ordered rules and all sampling laws, of the probability of an erroneous certificate is
\begin{equation}\label{eq:many}
 \sup\,\Pp\{s_N\le L,\ V_N>u_{s_N}\}
 =\Pp\{\exists j\in\{0,\ldots,L\}: U_{(j+1)}>u_j\}.
\end{equation}
In particular, if the same level $u\in(0,1)$ is prescribed for all sizes up to $k$, with $0\le k<N$, then
\begin{equation}\label{eq:one}
 \boxed{\ \sup\,\Pp\{s_N\le k,\ V_N>u\}
 =B_{N,k+1}(u)=\sum_{j=0}^k \binom Nj u^j(1-u)^{N-j}.\ }
\end{equation}
Both suprema remain the same if we consider only strictly feasible linear programs in $2L+2$ variables, with $L=k$ in \eqref{eq:one}, having a unique optimizer, at most one linear inequality per observation, and $s_n\le L+1$ for every $n$.
\end{theorem}

In words, the probability of an erroneous certificate never exceeds the probability that, for some $j\le L$, at most $j$ of the $N$ uniform points fall in $(0,u_j]$, and this bound cannot be improved. When a single level $u$ is prescribed, this is the probability that at most $k$ of the points fall in an interval of length $u$, whence the binomial sum in \eqref{eq:one}. Observe that all the terms of this sum are needed even if we know that $s_n\le k+1$ for every $n$, as the above linear programs show.

The theorem can be used as follows. We choose $u_j$ so that the right-hand side of \eqref{eq:many} is at most $\beta$, and we set $u_j=1$ for $j>L$. Then, $V_N\le u_{s_N}$ with confidence at least $1-\beta$. In practice, we need not compute $s_N$ exactly. It suffices to find a sublist, of size $\widehat s$, whose decision accepts all the omitted observations since, in this case, $\widehat s\ge s_N$ and $u_{\widehat s}$ is also a valid risk level. We remark that the argument fails for $d_N$, which can be smaller than $s_N$.

For a convex scenario program in $d$ variables with a unique optimizer of finite cost on every finite list, every boundary has at most $d$ elements \cite{CC05}, \cite[Lemma~2.10]{Cal10}, and $\Pp\{V_N>u\}\le B_{N,d}(u)$ also in the degenerate case \cite{CG08,ZY}. Since $B_{N,k+1}=B_{N,d}$ for $k=d-1$, the certificate based on the observed complexity improves on the classical one when $s_N\le d-2$. The supremum in \eqref{eq:many} is unchanged if we restrict attention to linear programs in $2L+2$ variables. It remains open whether \eqref{eq:one} is sharp for convex programs in $d$ variables when $d/2-1<k\le d-2$.

It is worth highlighting that the probability in \eqref{eq:one} is joint, and not conditional on the observed size. Consider, for instance, the problem of minimizing $x\in[0,1]$ subject to $x\ge Z_i$, for Bernoulli observations with parameter $p\in(u,1)$. We have $s_N=0$ precisely when all the observations are zero, in which case $V_N=p$. Hence, $\Pp\{V_N>u\mid s_N=0\}=1$, whereas the joint probability $(1-p)^N$ tends to $B_{N,1}(u)$ as $p\downarrow u$.

\Cref{thm:finite} in \appref{sec:pool} gives the corresponding sharp bound for sampling without replacement from a finite population. We obtain \cref{thm:rank} by letting the population size tend to infinity with $N$ fixed.

\subsection{Using the bound in practice}\label{sec:curve}

To compute \eqref{eq:many}, set $u_j=1$ for $L<j\le N$ and $q_j^*=1-u_j$. Let $h_m$ be the probability that the order statistics of $m$ independent uniform points satisfy $U_{(i)}\le u_{i-1}$ for $i=1,\ldots,m$, with $h_0=1$. If the first failure occurs at comparison $j+1$, exactly $j$ points lie in $(0,u_j]$, and these satisfy the first $j$ comparisons. Hence
\begin{equation}\label{eq:rec}
 1=\sum_{j=0}^m\binom mj h_j(q_j^*)^{m-j},\qquad 0\le m\le N,
\end{equation}
where $0^0=1$ and the term $j=m$ accounts for no failure. This recursion gives the required probability $1-h_N$.

For instance, with $N=1\,000$ and $u_j=0.008+0.0014j$, $0\le j\le10$, we obtain $1-h_N=0.00885829\ldots$. All eleven bounds thus hold simultaneously with confidence at least $99\%$. In \cref{ex:catalogue}, finding five observations that together rule out all less costly designs certifies a risk of at most $1.5\%$, whereas finding ten such observations certifies a risk of at most $2.2\%$. Adding the eleven separate bounds in \eqref{eq:one} gives $0.02511736\ldots$, which would fall short of the required confidence.

We may also add a common margin $t\in(0,1)$ to $s_N/N$. Taking $u_j=\min\{j/N+t,1\}$, we obtain from \eqref{eq:many}
\begin{equation}\label{eq:ks}
 \sup\,\Pp\{V_N-s_N/N>t\}
 =\Pp\left\{\max_{1\le i\le N}
       \left(U_{(i)}-\frac{i-1}{N}\right)>t\right\}.
\end{equation}
The maximum on the right is the one-sided Kolmogorov--Smirnov statistic, that is, the largest shortfall of the empirical distribution function of the $N$ uniform points below the uniform distribution function. Its $(1-\beta)$-quantile is hence the smallest distribution-free additive margin for ordered rules, and for $\beta\le1/2$ the simple choice $t=\sqrt{\log(1/\beta)/(2N)}$ suffices, by \cite[Corollary~2]{Reeve} and a reflection of the uniform variables. A related estimate of order $N^{-1/2}$ is given in \cite{GC26} for a selected compression augmented by training errors. Here, instead, the fraction $s_N/N$ refers to a smallest boundary, whose choice may depend on the entire sample.

\subsection{Comparison with the polynomial bound}\label{sec:poly}

Garatti and Campi \cite[Theorem~3, eq.~(7)]{GC25} assume consistency (\cref{def:consistent}). For rules that are both consistent and ordered, such as the scenario programs of \cref{ex:scenario}, their support lists coincide with our boundaries. We can therefore compare the two bounds for the same event.

Neither assumption (consistent and ordered) implies the other. In \cref{ex:conformal} with $r=1$, the sample $3,3,4$ and the sublist $3,3$ both give the threshold $3$, yet the sublist rejects the omitted $4$. Thus this ordered rule fails the consistency requirement. Conversely, \cref{prop:separate} gives a consistent rule for which \eqref{eq:one} fails.

For the prescribed risk levels, the polynomial bound of \cite{GC25} is the minimum of $\xi(1)$ over polynomials of degree at most $N$ satisfying
\begin{equation}\label{eq:gc}
 \frac{\xi^{(j)}(t)}{j!}\ge
 \binom Nj t^{N-j}\ind_{\{t<q_j^*\}},\qquad 0\le t\le1,\quad 0\le j\le N.
\end{equation}
Let $\widehat\xi$ be the unique polynomial of degree at most $L$ satisfying
\[
 \widehat\xi^{(j)}(q_j^*)/j!=\binom Nj(q_j^*)^{N-j},\qquad 0\le j\le L .
\]
These equations determine the coefficients successively, starting with the highest degree.

\begin{proposition}\label{prop:gc}
The minimum in \eqref{eq:gc} equals the probability in \eqref{eq:many} if and only if all the coefficients of $\widehat\xi$ in powers of $t$ are nonnegative.
\end{proposition}

For the confidence curve of \cite{GC25,CG23}, we have $L=N-1$ and $\widehat\xi(t)=(\beta/N)\sum_{m=0}^{N-1}t^m$. Hence the worst probability of exceeding this curve for an ordered rule is $\widehat\xi(1)=\beta$.

For a constant risk level, $L=k<N$ and $u_0=\cdots=u_k=u$, the polynomial bound reduces to
\begin{equation}\label{eq:polyconst}
 \min_{k\le m\le N}\frac{\binom Nk}{\binom mk}(1-u)^{N-m}.
\end{equation}
The proofs of \cref{prop:gc} and of these two assertions are given in \appref{app:gc}.

Table~\ref{tab:poly} compares \eqref{eq:polyconst} with $B_{N,k+1}(u)$ for $u=0.02$. With $k=10$, the sharp bound requires $1\,003$ observations for $99\%$ confidence, compared with $1\,138$ for the polynomial bound. For the eleven levels in \cref{sec:curve}, with $N=1\,000$, the corresponding bounds are $0.00886$ and $0.01507304\ldots$, and again only the former certifies $99\%$ confidence. In this example $\widehat\xi$ has negative coefficients, so that, by \cref{prop:gc}, the polynomial bound is strictly larger than the sharp one.

\begin{table}[htbp]
\centering
\caption{Sharp bound for ordered rules and polynomial bound on $\Pp\{s_N\le k,\ V_N>0.02\}$. Here $N$ is the smallest sample size for which the sharp bound is at most $0.01$; the last column gives the corresponding size for the polynomial bound.}\label{tab:poly}
\begin{tabular}{rrrrr}
\toprule
 & & \multicolumn{2}{c}{Value at $N$} & \\
\cmidrule(lr){3-4}
$k$ & $N$ & Sharp & Polynomial & Size for polynomial\\
\midrule
 3 & 499 & 0.0100 & 0.0324 & 580\\
 5 & 652 & 0.0099 & 0.0367 & 752\\
10 & 1\,003 & 0.0099 & 0.0426 & 1\,138\\
20 & 1\,649 & 0.0100 & 0.0482 & 1\,832\\
50 & 3\,444 & 0.0100 & 0.0540 & 3\,719\\
\bottomrule
\end{tabular}
\end{table}

For consistent rules, the bound in \eqref{eq:one} can fail even when every sample has a unique boundary.

\begin{proposition}\label{prop:separate}
Fix $1\le k<N$ and $0<u<1$, and put $p=\min\{1,u/(1-2^{-k})\}$. Over all sampling laws and projective rules with a single boundary of unrestricted size,
\[
 \sup\Pp\{s_N\le k,\ V_N>u\}
 \ge B_{N,k}(p)+\binom Nk p^k(1-u)^{N-k}
 > B_{N,k+1}(u).
\]
For $u\ge1-2^{-k}$ the first inequality is an equality. Both conclusions remain valid if the supremum is restricted to consistent rules.
\end{proposition}
The proof is given in \appref{app:cyclic}.

For instance, with $N=2$, $k=1$ and $u=1/2$, the supremum is one, whereas \eqref{eq:one} gives $3/4$. Here the boundary may be the entire sample, so the uniform bound required in \eqref{eq:classic} need not hold.

\section{A uniform bound on the boundary size}\label{sec:embed}

In \cref{sec:level} we considered the size $s_N$ of a smallest boundary on the sample at hand. We now assume that a bound on this size is known in advance, namely, that $s_n\le k$ almost surely for every $n$. This stronger assumption excludes the linear programs used to prove sharpness in \cref{thm:rank}, since for these programs $s_n$ may equal $k+1$ with positive probability.

For fixed $N,k$ and $\eps$, put
\[
 M_{N,k}(\eps)=\sup\,\Pp\{V_N>\eps\},
\]
where the supremum is taken over all sampling laws and ordered rules satisfying $s_n\le k$ almost surely for every $n$. We recall that, by \eqref{eq:trace}, a bound on the size of the smallest boundary that holds at every sample size is also a bound on the size of \emph{every} boundary.

Since $s_N\le k$ almost surely, the event in \eqref{eq:one} reduces to $\{V_N>\eps\}$. For $N>k$, \cref{thm:rank} therefore gives
\[
 M_{N,k}(\eps)\le B_{N,k+1}(\eps)
 =B_{N,k}(\eps)+b_{N,k}(\eps).
\]
For $N=k$ the same bound holds since $B_{k,k+1}(\eps)=1$. When the boundary is unique, \eqref{eq:classic} shows that the last term can be dropped altogether. Can we still drop it when several boundaries are allowed? If not, how much of this term must we retain? The answer involves a classical quantity from extremal combinatorics.

For $h\ge k$, let $\mpex_k(h)$ denote the largest number of $k$-element subsets of $[h]$ that can be selected subject to the condition that every $(k+1)$-element subset contains at least one unselected $k$-element subset. The limit
\[
 \pi_k=\lim_{h\to\infty}\frac{\mpex_k(h)}{\binom hk}
\]
is called the Tur\'an density of the $k$-dimensional simplex. It satisfies
\begin{equation}\label{eq:pi}
 \lambda_k:=\max\left\{\frac12,1-\frac4{k+2}\right\}
 \le\pi_k\le1-\frac1k,\qquad k\ge2.
\end{equation}
For $k=2$ the selected families are triangle-free graphs, and Mantel's theorem gives $\pi_2=1/2$. The upper bound follows from de Caen \cite[Theorem~3]{deCaen}. The lower bound $1-4/(k+2)$ is due to Gao et al.~\cite{Gao}. All our conclusions remain valid, with weaker constants, if $\lambda_k$ is replaced by $1/2$ or by the bound $1-O(1/k)$ of \cite{Pik}.

\Needspace{10\baselineskip}
\begin{theorem}[Uniformly bounded boundary size]\label{thm:main}
For $N\ge k\ge2$ and $0<\eps<1$,
\begin{equation}\label{eq:lower}
 \boxed{\quad B_{N,k}(\eps)+\pi_k b_{N,k}(\eps)
 \ \le\ M_{N,k}(\eps)\ \le\ B_{N,k+1}(\eps).\quad}
\end{equation}
If, in addition, $k(1-\eps)\le 1/2$, then
\begin{equation}\label{eq:limit}
 0\le \frac{M_{N,k}(\eps)}{b_{N,k}(\eps)}-\pi_k
 \le 2k\sqrt{1-\eps}.
\end{equation}
Both conclusions hold also if, in the definition of $M_{N,k}(\eps)$, we consider only sampling laws on finite sets and strictly feasible linear programs in $2k+2$ variables, with unique optimizers and at most one inequality per observation.
\end{theorem}

By \eqref{eq:lower}, at least a fraction $\pi_k$ of the last term $b_{N,k}(\eps)$ must be retained. For fixed $k$, \eqref{eq:limit} shows that $M_{N,k}(\eps)/b_{N,k}(\eps)$ tends to $\pi_k$ as $\eps$ tends to one, uniformly in $N\ge k$. Thus, $\pi_k$ is the largest coefficient of $b_{N,k}$ in the lower bound \eqref{eq:lower} that works for all $\eps$. Since the condition $k(1-\eps)\le1/2$ restricts \eqref{eq:limit} to violation levels close to one, its role is to identify the correct constant, rather than to provide a practical estimate.

Hence, even for strictly feasible convex scenario problems, the classical risk bound may fail if we replace the dimension by a bound on the support complexity. Indeed, for fixed $k\ge2$ and $\eps$, the worst probability $M_{N,k}(\eps)$ has order $N^k(1-\eps)^{N-k}$, whereas $B_{N,k}(\eps)$ is smaller by a factor proportional to $N$. This should be kept in mind also when a problem is perturbed in order to make its boundary unique, since the perturbation may increase the number of observations needed to determine the solution \cite{Mat}.

The proofs of \eqref{eq:pi} and \cref{thm:main} are given in \appref{app:uniform}.

\subsection{Accuracy of the bound as the complexity increases}\label{sec:growing}

We next show that the two bounds in \eqref{eq:lower} are close to each other when $k$ is large, whatever the sample size and the risk level.

\begin{corollary}\label{thm:growing}
For all $N\ge k\ge2$ and $0<\eps<1$,
\begin{equation}\label{eq:growing}
 0\le 1-\frac{M_{N,k}(\eps)}{B_{N,k+1}(\eps)}
 \le (1-\pi_k)\frac{b_{N,k}(\eps)}{B_{N,k+1}(\eps)}\le1-\lambda_k.
\end{equation}
The same estimate holds for the supremum restricted to the linear programs in $2k+2$ variables of \cref{thm:main}.
\end{corollary}
In words, the binomial sum $B_{N,k+1}(\eps)$, which by \cref{thm:rank} is the worst probability that $s_N\le k$ and $V_N>\eps$, also estimates the worst probability that $V_N>\eps$ when $s_n\le k$ almost surely for every $n$, with a relative error of at most $1-\lambda_k$, that is, $1/2$ for $k\le6$ and $4/(k+2)$ for $k\ge6$. If, moreover, $k\to\infty$ and $k(1-\eps)/((N-k+1)\eps)\to0$, then the last term $b_{N,k}(\eps)$ alone gives an asymptotically exact estimate. This holds, for example, for any $k\to\infty$ with $k=o(N)$ at a fixed violation level.

\begin{proof}
It suffices to subtract the lower bound in \eqref{eq:lower} from $B_{N,k+1}$ and to use \eqref{eq:pi}. The assertion on the last term alone follows since the successive ratios $b_{N,j-1}/b_{N,j}$ for $1\le j\le k$ are at most $k(1-\eps)/((N-k+1)\eps)$.
\end{proof}

\emph{Sample sizes.} Suppose that $s_n\le k$ almost surely at every size. For ordered rules, \eqref{eq:lower} brackets the sample size required for $\Pp\{V_N>\eps\}\le\beta$ between the first $N$ for which $B_{N,k}+\lambda_k b_{N,k}\le\beta$ and the first for which $B_{N,k+1}\le\beta$. For $k=10$, $\eps=0.02$ and $\beta=0.01$, these are $984$ and $1\,003$, compared with $935$ for a unique boundary by \eqref{eq:classic}.

Let $N_{\rm nec}$ and $N_{\rm suff}$ denote the necessary and sufficient sample sizes defined above. For all $k\ge2$ and $0<\eps,\beta<1$ we have
\[
 0\le N_{\rm suff}-N_{\rm nec}
 \le \left\lceil\frac{\log\lambda_k}{\log(1-\eps)}\right\rceil .
\]
Indeed, $B_{N+t,k+1}(\eps)\le B_{N,k}(\eps)+(1-\eps)^t b_{N,k}(\eps)$, since after exactly $k$ successes in $N$ trials all $t$ further trials must fail to keep the total at $k$. For $N=N_{\rm nec}$ and $t$ equal to the ceiling above, $(1-\eps)^t\le\lambda_k$, so the right-hand side is at most $\beta$. For $k=50$ and $\eps=0.02$ the gap is at most four.

\subsection{Representation by linear programs}\label{sec:lin}

So far, we have used linear programs only as examples, in order to establish lower bounds. We now show that, for the purpose of assessing the risk, every ordered rule can be represented by a linear program. One difference must be taken into account. An ordered rule may reject some of the observations used to make the decision, as in \cref{ex:conformal}, whereas the solution of a linear program satisfies all the constraints used to compute it. However, in order to determine the boundaries we only need to know whether the decision accepts the observations left out, and it is only on these observations that we require the rule and the linear program to agree.

On a list of $h$ observations, associate a linear inequality with each index. For $I\subseteq[h]$, solve the linear program with the inequalities indexed by $I$, keeping the objective and the deterministic constraints fixed. We say that the program \emph{represents} the rule on this list if the indices of the omitted inequalities violated by the optimizer form the set $F(I)$, for every $I$. In this case, the program and the rule have the same boundaries on every sublist.

We consider linear programs with a compact full-dimensional polytope as deterministic domain, a common strictly feasible point and a unique optimizer on every sublist. Each scenario imposes at most one linear inequality. Denote by $M^{\mplin}_{N,k}(\eps)$ the supremum defining $M_{N,k}(\eps)$ restricted to such programs of arbitrary finite dimension and to finite sampling laws.

\begin{theorem}[Linear representation of ordered rules]\label{thm:rep}
On a finite list of $h\ge1$ observations, a rule admits a linear programming representation if and only if it admits a ranking as in \eqref{eq:level}. When such a ranking exists and every sublist has a boundary of size at most $k$, one can construct a representation with at most $\sum_{j=0}^{\min(k,h)}\binom hj$ variables.

Moreover, for $N\ge k\ge1$ and $0<\eps<1$,
\begin{equation}\label{eq:lift}
 M^{\mplin}_{N,k}(\eps)=M_{N,k}(\eps).
\end{equation}
\end{theorem}
The proof of Theorem~\ref{thm:rep} is given in \appref{app:representation}, and its main steps are outlined at the end of this subsection.

The theorem implies, in particular, that any improvement of the upper bound in \eqref{eq:lower} valid for all these linear programs carries over to every ordered rule with the same uniform bound on the boundary size. Here it is important to allow the dimension to vary. For instance, if all the random constraints of a convex program depend on the variables only through a common projection of rank $k$, then the classical bound holds with $k$ in place of the dimension \cite{SFM}, that is, the tail of the risk is at most $B_{N,k}(\eps)$. An improvement valid only for such programs would not carry over to all ordered rules.

The main steps of the proof are as follows. We first associate a finite catalogue of decisions with the ranking and represent the catalogue by linear inequalities. We then approximate the law of the observations by a law on a finite set of indices. The representation is exact on each list, whereas the approximation gives the equality of suprema in \eqref{eq:lift}.

\section{A bound on the expected boundary size}\label{sec:deletion}\label{sec:mean}

For a projective rule, the identity \eqref{eq:didentity} gives
\[
 \Ee V_N=\frac{\Ee d_{N+1}}{N+1}\le\frac{\Ee s_{N+1}}{N+1}.
\]
We next use this inequality to bound the probability of a large risk under the sole size assumption $\Ee s_n\le k$ for every $n$.

Let $\overline M_{N,k}(\eps)$ denote the supremum of $\Pp\{V_N>\eps\}$ over all projective families subject to $\Ee s_n\le k$ at every size $n$, and over all sampling laws. Since $d_n\le s_n$, \eqref{eq:didentity} and Markov's inequality give $\overline M_{N,k}(\eps)\le k/((N+1)\eps)$. One may hope to improve the order $1/N$ by using the mean estimate simultaneously at all the sample sizes. The following theorem shows that this is not possible.

\begin{theorem}[Expected boundary size]\label{thm:mean}
For any fixed integer $k\ge2$ and $0<\eps<1$,
\begin{equation}\label{eq:markov}
 \lim_{N\to\infty} N\overline M_{N,k}(\eps)=\frac{k}{\eps}.
\end{equation}
The same limit holds if we consider only sampling laws on finite sets and strictly feasible linear programs as in \cref{sec:lin}, of arbitrary finite dimension and with $\Ee s_n\le k$ for every $n$.
\end{theorem}
The proof of Theorem~\ref{thm:mean} is given in \appref{app:mean}. In words, if we only know a bound $k\ge2$ on the expected support complexity, then $\Pp\{V_N>\eps\}$ may decrease as slowly as $k/(N\eps)$, even for strictly feasible linear programs, whereas for ordered rules it decays exponentially if $s_n\le k$ almost surely. This does not contradict the classical result for convex problems, since in \eqref{eq:markov} the dimension may vary with $N$.

\section{Scenario optimization with discarded constraints}\label{sec:bridge}

Consider the scenario program of \cref{ex:scenario} with $N$ observations, of which we may discard up to $r$ \cite{Cal10,CG11}. Let $V_{\rm fin}$ be the probability that the final solution $x_{\rm fin}$ violates a fresh constraint. We wish to certify that $V_{\rm fin}\le\eps$ with confidence $1-\beta$. We fix the discarding rule and the type of guarantee before sampling. The proofs are given in \appref{app:discard}.

\subsection{Optimal discarding}
G\"artner \cite[Theorem~1]{Ga15} showed that optimal removal preserves the LP-type structure under a strong nondegeneracy assumption, which implies that every subproblem has a unique boundary. We show below that, for scenario programs, the decision rule obtained by optimal discarding is ordered even when several boundaries are present.

\begin{proposition}[Optimal discarding]\label{prop:optremove}
Fix an integer $r\ge0$. For each list $T=(z_1,\ldots,z_n)$, let $x(T)$ minimize $f(x)$ among the decisions $x\in X$ that violate at most $r$ of the constraints $g(x,z_i)\le0$, $i\in[n]$. Assume the minimum is always attained and break ties by a fixed total order on $X$. Then the decision rule $T\mapsto x(T)$, with acceptance set $A(x)=\{z\in\cZ:g(x,z)\le0\}$, is ordered. Moreover,
\[
 I\in\cW(T)\quad\Longleftrightarrow\quad
 x(T_I)=x(T)\quad\text{and}\quad
 \{i\in[n]:g(x(T),z_i)>0\}\subseteq I.
\]
\end{proposition}

\emph{Checking the solution on a sublist.}
Before sampling, fix an integer $0\le k<N$ such that $B_{N,k+1}(\eps)\le\beta$. Mark the constraints violated by $x_{\rm fin}$ and start with $I=[N]$. Try deleting each unmarked constraint in turn. Solve the reduced problem with the same allowance $r$ and the same rule for ties, choosing the discards afresh. Restore the constraint if the solution changes. By \cref{prop:optremove} and \eqref{eq:one}, we can certify $V_{\rm fin}\le\eps$ as soon as $|I|\le k$, counting the marked constraints.

With $F$ the set of marked indices, a full pass takes at most $N-|F|$ additional solves and gives a boundary, since by upward closure a failed deletion cannot succeed later. If $|I|>k$, we may try another order or withhold the certificate.

\emph{A bound without additional solves.}
If $s_N\le K<N$ almost surely, \eqref{eq:one} gives $\Pp\{V_{\rm fin}>\eps\}\le B_{N,K+1}(\eps)$. To bound $s_N$ we use an argument related to Helly's theorem with tolerance \cite{MO}. A \emph{cover} meets every member of a family of sets. If a finite family of $d$-element sets requires at least $t$ points to cover it, some subfamily on at most $\eta(d,t)$ points does too. The least such number $\eta(d,t)$ is the Erd\H{o}s--Gallai number \cite{KL}.

\begin{proposition}[Boundary size after optimal discarding]\label{prop:tolerant}
Let $d\ge1$. Suppose that without discards every sublist has a boundary of size at most $d$. With up to $r$ optimal discards, every boundary $B$ satisfies
\begin{equation}\label{eq:tolerant}
 |B|\le\eta(d,r+1).
\end{equation}
For every $d\ge1$ and $r\ge0$ there are linear programs satisfying the hypothesis for which $s_N=d(r+1)$.
\end{proposition}

Thus any $K$ such that $\eta(d,r+1)\le K<N$ gives the bound $B_{N,K+1}(\eps)$. For fixed $d\ge2$, Tuza's bound \cite{Tuza} gives $\eta(d,r+1)=O_d((r+1)^{d-1})$. For $d\le2$, instead, \eqref{eq:tolerant} is attained, since $\eta(1,t)=t$ and, by the theorem of Erd\H{o}s and Gallai on $\tau$-critical graphs, $\eta(2,t)=2t$, which equal $d(r+1)$ for $t=r+1$; for $d\ge3$ the gap remains open for linear programs. Checking the solution on a sublist requires no knowledge of $\eta(d,r+1)$.

\subsection{Sequential removal of support constraints}

Rom\~ao, Papachristodoulou and Margellos \cite{RPM} first solve the scenario program. In each of the prescribed rounds they discard all current support constraints and solve again. In the fully supported case, the union of the successive support sets is a projective boundary for the certified acceptance set of \cite{RPM}, as shown in \cite[Proposition~B.2]{CalB}.

Testing only the last solution may destroy projectivity (\cref{ex:lastonly} in \appref{app:discard}). We thus accept a fresh constraint if \emph{all} solutions satisfy it. The risk $V_\cap$ of this joint test satisfies $V_{\rm fin}\le V_\cap$. We allow several boundaries at each stage. Under \eqref{eq:stableD} we determine all boundaries of the joint test and show that it inherits projectivity and ordering from the stage rules.

On a list $T$, start with $I_0=[n]$. At stage $j=0,\ldots,\ell$ apply rule $j$ to $T_{I_j}$. For $j<\ell$, put $I_{j+1}=I_j\setminus D_j(T_{I_j})$, where $D_j(T_{I_j})\subseteq I_j$ is the set of indices to be removed. Write $\Gamma_j$, $\cW_j$ and $\cB_j$ for the acceptance set, successful sets and boundaries of rule $j$. Using the original indices, we require that the same observations be removed from $T_I$ and from any successful sublist of $T_I$, that is,
\begin{equation}\label{eq:stableD}
 A\in\cW_j(T_I)\quad\Longrightarrow\quad D_j(T_A)=D_j(T_I),\qquad A\subseteq I,\quad j<\ell .
\end{equation}
For a projective stage rule with a unique boundary, \eqref{eq:trace} allows us to remove the entire boundary or its first few members in order of arrival.

\begin{proposition}[Cascades]\label{prop:cascade}
Under \eqref{eq:stableD}, the rule with acceptance set
$\Gamma_\cap(T)=\bigcap_{j=0}^{\ell}\Gamma_j(T_{I_j})$
is projective if the stage rules are projective, and ordered if they are ordered. In either case its boundaries are the inclusion-minimal sets among
\begin{equation}\label{eq:cascadeB}
 B_0\cup\cdots\cup B_\ell,\qquad B_j\in\cB_j(T_{I_j}),\quad 0\le j\le\ell .
\end{equation}
\end{proposition}

For ordered stages, save one successful set $A_j$ at each stage. By \eqref{eq:cascadeB} their union contains a boundary of the joint test. Thus \eqref{eq:one} certifies $V_{\rm fin}\le\eps$ if $|\bigcup_j A_j|\le k$. Count each index once, even if subsequently discarded.

\emph{Complete removals.}
Suppose that almost surely at every sample size each sublist of length at least $d$ has a unique ordinary boundary of size $d$. We call its members the supports. After $q$ complete removals, $r=qd$ and the $q+1$ support sets are disjoint. Their union is the unique boundary of the joint test. Hence for $N\ge r+d$, \eqref{eq:classic} gives \cite[Theorem~3]{RPM}
\[
 \Pp\{V_{\rm fin}>\eps\}\le\Pp\{V_\cap>\eps\}=B_{N,r+d}(\eps).
\]

\emph{A last partial removal.}
After $q$ complete removals, discard the first $a$ of the next $d$ supports in order of arrival and solve once more \cite{RMP}. Here $r=qd+a$, $0<a<d$ and $N\ge r+d$. Only the last two support sets can intersect. If they have $h$ indices in common, the unique boundary of the joint test has size
\[
 s_N=qd+d+(d-h)=(q+2)d-h .
\]
For a bound on every sample, use $s_N\le(q+2)d$. When $N\ge(q+2)d$, \eqref{eq:classic} gives $B_{N,(q+2)d}(\eps)$ \cite[Theorem~3 and Fig.~3]{RMP}. To certify a prescribed risk $\eps$ using the observed overlap, check whether $h\ge(q+2)d-k$. In fact, \eqref{eq:one} gives
\[
 \Pp\{h\ge(q+2)d-k,\ V_{\rm fin}>\eps\}\le B_{N,k+1}(\eps).
\]
The first bound uses uniqueness and a uniform bound on the boundary size. The second uses the observed size, which accounts for the additional binomial term. To let $\eps$ depend on $s_N$, prescribe a nondecreasing curve before sampling as in \cref{sec:curve} and use \eqref{eq:many}.

\subsection{Other ways of choosing the discards}

\emph{Discarding according to a fixed score.}
Assign each observation a score by a function fixed before sampling. Discard the $r$ highest scores, breaking ties in order of arrival, and solve the ordinary problem on the remaining observations. Deleting a retained observation leaves the discards unchanged. Hence only the deletion of a support of the retained problem can change the solution. If $d$ constraints suffice to determine the ordinary solution on every sublist, there are at most $d$ such observations.

\emph{A bound on the number of influential observations.}
More generally, suppose that at each size $n\ge r+1$ the rule discards $r$ observations and satisfies all retained constraints. For $n\ge r+2$, let $C_r(S_n)$ contain those retained indices whose individual deletion changes the decision when the entire procedure, including the choice of discards, is repeated \cite[Assumption~1]{CalA}. We may include additional retained indices. Assume that the discards and $C_r(S_n)$ are measurable functions of the sample.

For $0<\eps<1$ and an integer $k\ge1$, put $c_n=\binom nk$, $t=\lfloor(k+1)/\eps\rfloor-1$ and $\theta=k/((t+1)\eps)$. Define
\begin{equation}\label{eq:U}
 U_{N,k}(\eps)=
 \begin{cases}
  1-(c_N/c_t)(1-\theta),& k\le N\le t,\\
  (c_N/c_t)(1-\eps)^{N-t}\theta,& N\ge t .
 \end{cases}
\end{equation}

\begin{corollary}[Sample and discard]\label{cor:A}
Let the observations be independent with common law $P$, and suppose that the decision determines the acceptance set. Under the preceding removal property,
\begin{equation}\label{eq:Amean}
 \Ee V_N\le\frac{r+\Ee|C_r(S_{N+1})|}{N+1},\qquad N\ge r+1 .
\end{equation}
Fix $0<\eps<1$ and an integer $\zeta\ge1$. Put $k=r+\zeta$ and let $N\ge k$. If $|C_r(S_n)|\le\zeta$ almost surely for $\min\{N,t\}<n\le\max\{N,t+1\}$, then
\begin{equation}\label{eq:A}
 \Pp\{V_N>\eps\}\le U_{N,r+\zeta}(\eps).
\end{equation}
\end{corollary}

For fixed scores we may thus take $\zeta=d$ and use $U_{N,r+d}(\eps)$. In general the bound on $|C_r(S_n)|$ must hold at every size specified in \cref{cor:A}. A count on the final sample alone is insufficient.

\emph{Arbitrary discards followed by reoptimization.}
Even if no bound $\zeta$ is available, we can discard $r$ observations in any manner and apply a fixed ordinary rule satisfying \eqref{eq:classic} with $k=d$ to the remaining list. For each fixed set of omissions the remaining observations are independent with law $P$. Taking the union over all such sets gives
\[
 \Pp\{V_{\rm fin}>\eps\}\le\binom Nr B_{N-r,d}(\eps),\qquad N-r\ge d .
\]
This crude bound holds for any choice of the discards. For convex programs in $d$ variables, \cite[Theorem~2.1]{CG11} gives the bound $\binom{r+d-1}{r}B_{N,r+d}(\eps)$ under Assumptions~2.1 and~2.2 therein. In particular, the final solution must violate all discarded constraints almost surely.

\subsection{Choice of the sample size and certification}

Table~\ref{tab:discard} summarizes the risk bounds under the assumptions stated above for each discarding rule. We choose $N$ so that the bound on $\Pp\{V_{\rm fin}>\eps\}$ is at most $\beta$. Conversely, for a given $N$ we may take the smallest $\eps$ for which the bound is at most $\beta$, if one exists. For $B_{N,j}(\eps)$ this gives the $(1-\beta)$-quantile of the $\mathrm{Beta}(j,N-j+1)$ law.

\begin{table}[!ht]
\centering
\caption{Risk bounds after discarding constraints. $N$ includes the discards. We omit the argument $\eps$ in $B$ and $U$, defined in \eqref{eq:bin} and \eqref{eq:U}, respectively.}\label{tab:discard}
\small\smallskip
\renewcommand{\arraystretch}{1.18}
\begin{tabular*}{\linewidth}{@{\extracolsep{\fill}}lll@{}}
\toprule
\emph{Discarding rule} & \emph{Sample size} & \emph{Bound on $\Pp\{V_{\rm fin}>\eps\}$}\\
\midrule
Optimal, up to $r$ discards ($K\ge\eta(d,r+1)$) & $N>K$ & $B_{N,K+1}$\\
Complete rounds ($r=qd$) & $N\ge r+d$ & $B_{N,r+d}$\\
Last round partial ($r=qd+a$, $0<a<d$) & $N\ge(q+2)d$ & $B_{N,(q+2)d}$\\
Discard the $r$ highest scores (fixed scoring rule) & $N\ge r+d$ & $U_{N,r+d}$\\
At most $\zeta$ influential retained indices (\cref{cor:A}) & $N\ge r+\zeta$ & $U_{N,r+\zeta}$\\
Arbitrary discards, then reoptimize under \eqref{eq:classic} & $N\ge r+d$ & $\binom Nr B_{N-r,d}$\\
\bottomrule
\end{tabular*}
\end{table}

\section{Conclusions}\label{sec:end}

In this paper, we studied the risk of decisions computed from a finite sample of independent observations, for a general class of decision rules that includes scenario programs, convex hulls and conformal thresholds computed on calibration data. The central object is the family of boundaries, that is, of the minimal subcollections of observations that determine the decision, which may be several and of different sizes on the same sample. For projective rules, restricting the sample to any one of its boundaries leaves the risk unchanged almost surely, and the mean risk at sample size $N$ is the expected fraction of observations common to all the boundaries of a sample of size $N+1$. For ordered rules, which correspond to LP-type problems, we determined the exact worst-case probability of an erroneous certificate when the risk level is a nondecreasing function of the size of a smallest boundary, and we showed that this bound fails for projective rules that are not ordered. Hence, the binomial tail $B_{N,k+1}(\eps)$ can be used whenever a successful subcollection of $k$ observations is found, with no assumption on the uniqueness of the boundary. If $k$ observations are known in advance to suffice, the classical bound with $k$ in place of the number of variables may fail, even for strictly feasible linear programs, which answers negatively a question of Garatti and Campi \cite[Remark~2]{GC25}. A uniform bound on the boundary size gives an exponential decay of the probability of a large risk, whereas a bound on the expected size only gives a decay of order $1/N$. Finally, the theory applies to scenario programs with discarded constraints, where even a constraint that is ultimately discarded may be indispensable in determining the solution.

Several interesting aspects remain open to further investigation. For instance, the exact value of $M_{N,k}(\eps)$ is unknown, in particular at small violation levels. Linear programs of arbitrary dimension give the same supremum as all ordered rules, yet $2k+2$ variables suffice for our lower bound; can the same supremum be obtained with a number of variables depending on $k$ alone? Similarly, it is not known whether $B_{N,k+1}(\eps)$ remains sharp for convex programs in $d$ variables when $k$ is close to $d$, nor whether the Erd\H{o}s--Gallai bound $\eta(d,r+1)$ on the boundary size after optimal discarding is attained by linear programs in $d\ge3$ variables.

\appendix
\section*{Appendices}
\section{Proofs for the risk at the observed complexity}\label{app:rank}

\subsection{The finite population problem}\label{sec:pool}

Given a list of $H$ observations, we draw an $N$-subset $I$ of $[H]$ uniformly at random and apply the rule to the corresponding sublist in its original order. Denote by $s(I)$ the size of a smallest boundary of this sublist. In place of the risk we now count how many of the $H-N$ omitted observations the decision rejects, namely $v(I)=|F(I)|$. Write $Y_{(1)}<\cdots<Y_{(N)}$ for the ordered elements of $I$.

\begin{apptheorem}[Sampling without replacement]\label{thm:finite}
Let $H\ge N>L\ge0$ and let $0\le a_0\le\cdots\le a_L\le H-N$ be integers. The maximum, over all populations of $H$ observations and all ordered rules, of the probability that $s(I)\le L$ and $v(I)\ge a_{s(I)}$ is
\begin{equation}\label{eq:finite}
 \max\,\Pp\{s(I)\le L,\ v(I)\ge a_{s(I)}\}
 =\Pp\{\exists j\in\{0,\ldots,L\}:Y_{(j+1)}>a_j+j\}.
\end{equation}
The upper bound holds for each population on which \eqref{eq:level} holds for all sublists, and the maximum is attained by a population of distinct labels and a linear program with the properties in \cref{thm:rank}.
\end{apptheorem}

For a common threshold $a_j=a$ and $L=k$, the event on the right of \eqref{eq:finite} reduces to $Y_{(k+1)}>a+k$, since $Y_{(j+1)}-j$ is nondecreasing in $j$. This is the event that at most $k$ sampled indices belong to $[a+k]$. We thus obtain the hypergeometric counterpart of \eqref{eq:one},
\begin{equation}\label{eq:hyper}
 \max\,\Pp\{s(I)\le k,\ v(I)\ge a\}
 =\binom HN^{-1}\sum_{i=0}^k \binom{a+k}i\binom{H-a-k}{N-i}.
\end{equation}
Here, a binomial coefficient is zero when its lower index is outside the admissible range.

We prove \cref{thm:finite} in the next three subsections and derive \cref{thm:rank} in \appref{app:rankproof}.

\subsection{Counting the samples}\label{app:count}

We set $c_j=a_j+j$ and $r_j=H-c_j$, and we call an $N$-subset $I$ selected if $s(I)\le L$ and $v(I)\ge a_{s(I)}$. For each selected $I$ we fix a smallest boundary $A$, of size $j=s(I)$. Then, $w(A)=w(I)$ and $F(A)=F(I)$. Among the labels outside $A$, those accepted are
\[
 D_A=[H]\setminus(A\cup F(A)),\qquad
 I\setminus A\subseteq D_A,\qquad |D_A|=H-j-v(I)\le r_j .
\]
We claim that the number of selected subsets is at most
\begin{equation}\label{eq:minor}
 \#\{J\subseteq[H]: |J|=N,\ \exists j\le L:\ |J\setminus[r_j]|\le j\}.
\end{equation}
Reflecting the labels by $i\mapsto H+1-i$ turns the condition into $|J\cap[c_j]|\le j$ for some $j$, and division by $\binom HN$ then gives the right-hand side of \eqref{eq:finite}.

In order to prove the claim, choose distinct real numbers $t_1,\ldots,t_H$. For each selected $I$ we form an $N$ by $H$ matrix, whose first rows are the coordinate rows $e_i^\top$, $i\in A$. For each $i\in I\setminus A$ we append the row $(\varphi_i(t_1),\ldots,\varphi_i(t_H))$, where
\[
 \varphi_i(t)=\prod_{\ell\in D_A\setminus\{i\}}\frac{t-t_\ell}{t_i-t_\ell}.
\]
On the labels in $D_A$ this row is one at $i$ and zero elsewhere. We denote by $f_I(I')$ the determinant obtained by retaining the columns indexed by $I'$ in increasing order.

Observe that $f_I(I)=\pm1$. A nonzero determinant requires $A\subseteq I'$, hence $w(I')\ge w(A)=w(I)$. In case of equality, $I'\setminus A\subseteq D_A$ by \eqref{eq:level}, and interpolation then forces $I'=I$. Arranging the selected subsets in increasing order of their values thus gives a triangular matrix $(f_I(I'))$ with nonzero diagonal, whence the functions $f_I$ are linearly independent.

To bound the dimension of their span, let $W$ be the $H$ by $H$ Vandermonde matrix with entries $W_{\ell i}=t_i^{\ell-1}$, which is invertible since the $t_i$ are distinct. Writing the matrix of $I$ as $C_IW$, where $C_I$ is the $N$ by $H$ matrix of coefficients in the basis given by the rows of $W$, the Cauchy--Binet formula gives
\[
 f_I(I')=\sum_{|K|=N}\det C_I[\,\cdot\,,K]\,\det W[K,I'] .
\]
The functions $I'\mapsto\det W[K,I']$, for the $N$-subsets $K$ of $[H]$, are linearly independent, since the $N$th compound matrix of $W$ is invertible. Each interpolation row has coefficients only in the first $r_j$ positions, since $\deg\varphi_i<|D_A|\le r_j$. Hence $\det C_I[\,\cdot\,,K]\ne0$ requires $|K\cap[r_j]|\ge N-j$, that is, $|K\setminus[r_j]|\le j$. Thus, all the $f_I$ lie in the span of the functions indexed by the union in \eqref{eq:minor}, and their number is at most the number of such $K$, which proves the claim. Notice that, since a common basis is used for all $j$, a set $K$ in the union is counted only once.

\paragraph{Relation to earlier counts.}
This dimension argument is related to Alon and Kalai \cite[Theorem~4.1]{AK}. For a single threshold $a>0$, the upper bound in \eqref{eq:hyper} also follows from Pikhurko's result on weak saturation \cite[Theorem~1.1]{Pikh01}, since each selected set completes, on $N+a$ labels with a prescribed $k$-element core, a family that is a pyramid in the terminology of \cite{Pikh01}. The interpolation argument above, instead, treats all the thresholds together.

\subsection{An attaining rule}\label{app:attain}

We adapt the stopping construction of Paccagnan and Tirlea \cite[Construction~5]{PT} to arbitrary nondecreasing thresholds. At level $j=0,\ldots,L$, we introduce one decision for each $j$-subset $E$ of $[c_j]$. The decision accepts all the labels above $c_j$ and, among the others, exactly the exceptions $E$. We prefer lower levels, with a fixed order within each level, and put last a decision accepting everything.

For a sample $I$, the first feasible level is the first $j$ with $|I\cap[c_j]|\le j$. If there is such a level, then $|I\cap[c_j]|=j$ since, when $j>0$, there were already at least $j$ labels in $[c_{j-1}]$. The decision is uniquely specified by $E=I\cap[c_j]$, and this set alone makes every lower level infeasible. Dropping any of its members makes level $j-1$ feasible when $j>0$, since $I\cap[c_{j-1}]=E$ at the first feasible level. Hence, $s(I)=j$ and $v(I)=c_j-j=a_j$.

If all levels fail, then the $L+1$ smallest distinct labels of $I$ already force these failures, whereas any $L$ labels permit a decision at level $L$; hence $s(I)=L+1$. Since repeated labels impose no additional requirements, this proves equality in \eqref{eq:finite}, together with the uniform bound $s\le L+1$.

\subsection{Realization in \texorpdfstring{$2L+2$}{2L+2} variables}\label{app:realize}

We now realize these decisions by means of a strictly feasible linear program. As variables, we use the $2L+1$ coefficients of a polynomial $\varphi$ of degree at most $2L$ and a scalar $v$, and maximize $v$. An active label $i\le c_L$ imposes $\varphi(i)\le0$, whereas labels above $c_L$ impose no restriction. We associate with $(j,E)$ the polynomial
\[
 \varphi_{j,E}(z)=
 \begin{cases}
 (c_j+1/2-z)\displaystyle\prod_{i\in E}(z-i)^2,&j<L,\\[3pt]
 \displaystyle\prod_{i\in E}(z-i)^2,&j=L .
 \end{cases}
\]
At an active label $i$, $\varphi_{j,E}(i)>0$ precisely when the decision rejects $i$. We give these points distinct heights in $(0,1)$, with larger heights for more preferred decisions, and represent the last decision by the origin.

The following observation will ensure that convex combinations introduce no better feasible point. For a sample $I$, we take as witness $A$ its exceptions at the first feasible level, or the $L+1$ smallest distinct active labels when all levels fail. For a small $\delta\in(0,1)$ put
\[
 g_A(\varphi)=\sum_{i\in A}\delta^i \varphi(i).
\]
At any generating decision infeasible on $A$, the first nonzero evaluation on $A$ in increasing order is positive. Indeed, negative evaluations can occur only above the cutoff $c_j$, whereas a positive evaluation requires $i\le c_j$. Thus, $g_A(\varphi)>0$ for sufficiently small $\delta$, simultaneously for the finitely many choices. On the other hand, every decision feasible on $A$ has $g_A(\varphi)=0$. To verify this, observe that, when the chosen level is $j$, every feasible level is at least $j$ and every label of $A$ is below or at its cutoff, hence it must be an exception. When all levels fail, only the origin is feasible. Notice that the witness also forces the same decision as $I$.

Choose $m>0$ no larger than one and no larger than any positive value of $g_A$ just obtained. We include a small full-dimensional closed box about the constant polynomial $-1/2$ at a sufficiently negative height, so that $-1<\varphi(i)<0$ at all active labels and $v<-H/m-1$ throughout the box. We then take the convex hull of the box and the generating points as the deterministic domain. The center of the box is strictly feasible.

For a feasible convex combination, let $b$ denote the weight of the box and $r$ the weight of the points infeasible on $A$. Since $g_A(\varphi)\le0$, we have that $mr\le Hb$. Writing $v_*$ for the height of the preferred feasible generating point, we obtain
\[
 v\le(1-b-r)v_*+r-b(H/m+1)\le v_*-b .
\]
Thus, $b=r=0$ at optimality, and the preferred point is the unique optimizer. This verifies the claim on every sample, including the empty one.

\subsection{Proof of Theorem~\ref{thm:rank}}\label{app:rankproof}

We start by proving the upper bound. Draw a population of $H$ independent observations with law $P$. For each choice of the $N$ retained indices, the retained and omitted lists, each in its original order, are independent samples of sizes $N$ and $H-N$. Thus, after averaging over the population, the probability in \eqref{eq:finite} is the same as for the first $N$ indices. Conditional on these first $N$ observations, the proportion of violations among the others converges almost surely to $V_N$. Let us take $a_j=\lfloor(H-N)u_j\rfloor$. Then, on the event on the left of \eqref{eq:many}, we eventually have $v([N])\ge a_{s_N}$. Fatou's lemma and \cref{thm:finite} then give the desired upper bound on letting $H$ tend to infinity. Indeed, $Y_{(i)}/H$ converge jointly in distribution to $U_{(i)}$, as follows by drawing the indices independently, since the chance of a repetition is at most $\binom N2/H$. Moreover, the limiting distribution gives zero probability to equality at any threshold.

For the reverse inequality, we take $a_j=\lfloor Hu_j\rfloor+1$, which is admissible for sufficiently large $H$, and we consider the attaining linear program of \cref{thm:finite}. We draw $N$ indices independently and uniformly from $[H]$ and observe that, conditional on distinctness, the selected set is uniform. On the event counted in \eqref{eq:finite} the risk is $v(I)/H\ge a_{s(I)}/H>u_{s(I)}$, since the optimizer satisfies all the sampled constraints. Repetitions do not increase the support complexity. Letting $H$ tend to infinity proves the lower bound, including the asserted dimension and support restrictions, which concludes the proof. \hfill$\square$

\subsection{The polynomial bound}\label{app:gc}

We first prove \cref{prop:gc}. By testing each monomial in \eqref{eq:rec} we obtain
\[
 \xi(1)=\sum_{j=0}^N h_j\,\xi^{(j)}(q_j^*)/j!.
\]
The inequalities at zero in \eqref{eq:gc} require nonnegative coefficients and, for such coefficients, $\xi^{(j)}(t)/t^{N-j}$ is nonincreasing for $t>0$. Hence, the remaining conditions reduce to the lower bounds at $q_j^*$ for $j\le L$, taken from the left. Since every $h_j$ is positive, equality with $1-h_N$ requires equality in all these bounds and zero coefficients above degree $L$, which gives $\widehat\xi$. Conversely, if the coefficients of $\widehat\xi$ are nonnegative, then $\widehat\xi$ is feasible. Finally, a minimum exists, since $\xi(t)=t^N$ is feasible and the nonnegative coefficients with sum at most one form a compact set.

We next consider the polynomial $\widehat\xi(t)=(\beta/N)\sum_{m=0}^{N-1}t^m$, with $L=N-1$ and $0<\beta<1$. Division of the interpolation equations by $\binom Nj(q_j^*)^{N-j}$ gives
\[
 1=\frac{\beta}{N}\sum_{m=j}^{N-1}
       \frac{\binom mj}{\binom Nj}(q_j^*)^{m-N}.
\]
The right-hand side decreases from infinity to a value below one as $q_j^*$ increases from zero to one. At a fixed argument it decreases with $j$, hence the thresholds $1-q_j^*$ increase and are admissible in \cref{thm:rank}. These thresholds define the curve of \cite{GC25,CG23} and, since the coefficients of $\widehat\xi$ are positive, \cref{prop:gc} applies.

Finally, we prove that the minimum in \eqref{eq:gc} is given by \eqref{eq:polyconst} when the risk level is constant. We denote by $Q$ the number in \eqref{eq:polyconst} and put $q=1-u$. For $m\ge k$, the monomial $c\,t^m$ satisfies \eqref{eq:gc} if and only if $c\ge q^{N-m}\binom Nj/\binom mj$ for all $j\le k$. The ratio of the binomial coefficients is nondecreasing in $j$, hence the condition for $j=k$ implies the others, and $Q$ is attained by a monomial. Conversely, let $c_m\ge0$ be the coefficients of any feasible $\xi$. By the definition of $Q$ we have $Q\binom mk q^{m-k}\le\binom Nk q^{N-k}$ for $k\le m\le N$, while \eqref{eq:gc} with $j=k$ gives $\sum_{m\ge k}c_m\binom mk q^{m-k}\ge\binom Nk q^{N-k}$. Therefore, $\xi(1)\ge\sum_{m\ge k}c_m\ge Q$. \hfill$\square$

\subsection{Proof of Proposition~\ref{prop:separate}}\label{app:cyclic}

An observation is active with probability $p$ and neutral otherwise. Active points $(i,x)$ are uniform on $[h]\times(0,1)^h$, with $h>k$. Say that $(i,x)$ beats $(j,y)$ if $i\ne j$ and the fractional part of $x_j-y_i$ lies in $(0,\gamma)$, where $\gamma=(1-u/p)^{1/k}\le1/2$. A set of $k$ active points with distinct labels wins if each beats every active point outside the set. Two sets cannot win, since a point in each of the two set differences would have to beat the other.

The decision is the multiset of the winning points if a winner exists, and of all active points otherwise. The decision identifies a winner if and only if it contains exactly $k$ points with distinct labels, since these points win if there are no other active observations. It accepts all neutrals and, if there is a winner, all active points beaten by every member of the winner.

This rule is invariant under permutations. A winning set persists precisely when each of its members beats every new active point. A second occurrence of a winning label prevents either copy from belonging to a winning set. In the absence of a winner, adding any active point changes the decision, since it either enlarges the multiset or gives a winner. Thus the rule is consistent, including on lists with repetitions. The unique boundary is the winning set if one exists, and the set of all active indices otherwise.

Given $k$ active points with distinct labels, a fresh active point loses to all with probability $c_h=(1-k/h)\gamma^k$ by independence of the $k$ coordinates used. Thus $V_N\ge p(1-c_h)>u$. Each fixed set of $k$ indices wins with probability $p^k\prod_{i=0}^{k-1}(1-i/h)\,(1-p+p c_h)^{N-k}$. Summing over these disjoint events, adding $B_{N,k}(p)$ for fewer than $k$ active points and letting $h\to\infty$ gives the lower bound. As a function of $p$, it equals $B_{N,k+1}(u)$ at $p=u$ and has derivative $k\binom Nk p^{k-1}[(1-u)^{N-k}-(1-p)^{N-k}]>0$ for $p>u$.

For any projective rule, on the event in question a smallest boundary extends to a successful $k$-set $I$ with $V(S_I)=V_N$ by \cref{sec:retention}. For fixed $I$, success with $V(S_I)>u$ has probability $\Ee[\ind_{\{V_k>u\}}(1-V_k)^{N-k}]\le(1-u)^{N-k}$. Summing over $I$ gives the matching upper bound when $p=1$.

If only projectivity is required, we may also accept all sampled active points. Their continuous marks are almost surely distinct, so this changes neither omitted tests nor risks and preserves projectivity almost surely. \hfill$\square$

\Needspace{12\baselineskip}
\section{Proofs for the uniform bound}\label{app:uniform}

\subsection{The Tur\'an density and its bounds}\label{app:turan}

Let $\calH$ be a family of $k$-element subsets of $[h]$ such that every $(k+1)$-element subset contains at least one $k$-element subset outside $\calH$. We call the members of $\calH$ edges. Thus, $\calH$ is a $k$-uniform hypergraph containing no complete hypergraph on $k+1$ vertices. The largest possible edge density is $\rho_h=\mpex_k(h)/\binom hk$.
Restricting a family of maximum density to a uniformly chosen set of $h-1$ vertices preserves its density in expectation. Hence $\rho_h\le\rho_{h-1}$ for $h>k$, and the limit $\pi_k$ exists.

The $k$-sets outside $\calH$ form a Tur\'an system. Their minimum limiting density is $1-\pi_k$. Since a single $k$-set suffices on $k+1$ vertices, de Caen's bound \cite[Theorem~3]{deCaen} with $s=\ell=k+1$ gives
\[
 1-\pi_k\ge \frac{1}{\binom{k+1}{k}-1}=\frac1k.
\]

For the first lower bound in \eqref{eq:pi}, we order the labels and color them independently red or blue with equal probabilities, and we select a $k$-set if its two largest labels have different colors. Of the three largest labels in any $(k+1)$-set, two have the same color, and deleting the third leaves an unselected $k$-set. The expected fraction of selected sets is $1/2$.

For the other lower bound, Pikhurko \cite[Theorem~1.1]{Pik} showed that $1-\pi_k=O(1/k)$, and Gao et al.~\cite{Gao} obtained $1-\pi_k\le4/(k+2)$.

\subsection{Proof of the lower bound in Theorem~\ref{thm:main}}\label{app:lower}

The upper bound in \eqref{eq:lower} follows at once from \eqref{eq:one} for $N>k$, and equals one for $N=k$. For the lower bound, fix a family $\calH$ as in \appref{app:turan}.

With probability $1-p$ the observation is neutral. With probability $p$ it is active and carries a label drawn uniformly from $[h]$. We call a set of active labels admissible if it has fewer than $k$ elements or if it is an edge of $\calH$. Every inadmissible set contains an inadmissible $k$-subset, as follows at once from the defining property of $\calH$.

For each admissible set $A$ we introduce a decision that accepts precisely the active labels in $A$ and all the neutral observations. We prefer smaller sets, breaking ties in a fixed order, and put last a decision accepting everything.

If the set of observed active labels is admissible, then this set is itself the preferred feasible decision. If it is inadmissible, then a single inadmissible $k$-subset forces the last decision. Thus, $s\le k$ in both cases. Every admissible decision has violation probability at least $p(1-k/h)$. We take $p>\eps$ and then $h$ sufficiently large, so that this quantity exceeds $\eps$.

We first count all the samples having fewer than $k$ active observations. Among the samples with exactly $k$ active observations, we count also those with distinct labels forming an edge. We then obtain
\[
 q_N(\eps)\ge B_{N,k}(p)+b_{N,k}(p)\frac{k!\,|\calH|}{h^k}.
\]
We choose $|\calH|=\mpex_k(h)$, let $h$ tend to infinity, and only then let $p$ decrease to $\eps$. This order of the limits takes care of the strict inequality in the definition of $q_N$, which concludes the proof.

\subsection{The linear program in \texorpdfstring{$2k+2$}{2k+2} variables}\label{app:poly}

We verify the dimension assertion in \cref{thm:main}. We use the polynomial coefficients and the height of \appref{app:realize}, with $L=k$ and $H=h$. A neutral observation imposes no restriction, and an active label $i$ imposes $\varphi(i)\le0$. For each admissible $A$ we use the polynomial
\[
 \varphi_A(z)=\prod_{i\in A}(z-i)^2
\]
with the empty product equal to one. We assign distinct heights in $(0,1)$ respecting the preference, with higher points for smaller sets. The origin represents the decision accepting everything.

For the observed active labels $S$, we take $T=S$ if $S$ is admissible, and otherwise we take any inadmissible $k$-subset of $S$. The same decision is chosen on $T$ and on $S$. The sum $g_T(\varphi)=\sum_{i\in T}\varphi(i)$ is zero on every generating point feasible on $T$, and at least one on every infeasible one, since the labels are integers. Thus, the box and convex hull argument in \appref{app:realize} applies with $m=1$, and it gives strict feasibility and the required unique optimizer on every sample.

The number of variables thus depends only on $k$, whereas the number of deterministic inequalities may grow with the number $h$ of labels.

\subsection{The coefficient at high violation levels}\label{app:density}

Put $\vartheta=1-\eps$ and suppose that $k\vartheta\le1/2$. We first reduce the problem to samples of size $k$. The rules in \cref{thm:main} are projective and satisfy $d_n\le s_n\le k$ almost surely. Taking $f=\ind_{(\eps,1]}$ in \eqref{eq:didentity} gives
\[
 (1-k/n)q_n(\eps)\le \vartheta q_{n-1}(\eps),\qquad n>k.
\]
Iterating from $k$ to $N$ yields
\begin{equation}\label{eq:pool}
 \frac{q_N(\eps)}{\binom Nk\vartheta^{N-k}}\le q_k(\eps)=:q .
\end{equation}

Draw $h\ge k+1$ observations, and join a $k$-subset of indices by an edge when the decision on the corresponding sublist, in its original order, has violation probability greater than $1-\vartheta$. If all the $k$-subsets of $k+1$ given indices are edges, then the decision on at least one of them accepts the omitted observation, since at most $d_{k+1}\le k$ individual deletions leave an unsuccessful sublist. For a prescribed removal, the probability that the remaining sublist gives an edge and accepts the omitted observation is at most $\vartheta q$, by independence. Thus, the expected number of complete $(k+1)$-sets is at most $\binom h{k+1}(k+1)\vartheta q$.

Removing at most one edge per complete set destroys all such sets. Comparing the expected number of edges with $\mpex_k(h)$ then yields
\begin{equation}\label{eq:clique}
 q\le \rho_h+(h-k)\vartheta q .
\end{equation}
To estimate $\rho_h$, we replace each vertex of an extremal family by a group of $s$ vertices and use all the choices of one vertex from each of the $k$ groups corresponding to an edge. A complete $(k+1)$-set would have to use distinct groups, since $k\ge2$, and it would give a complete set in the original family. Thus,
\[
 \pi_k\ge\lim_{s\to\infty}
 \frac{\mpex_k(h)s^k}{\binom{hs}k}
 =\rho_h\prod_{i=0}^{k-1}(1-i/h).
\]
The product is the probability of obtaining distinct labels in $k$ independent uniform draws from $[h]$. Two specified draws coincide with probability $1/h$. Summing over the pairs and using $\rho_h\le1$, we then obtain
\[
 0\le \rho_h-\pi_k
 \le \rho_h\left[1-\prod_{i=0}^{k-1}(1-i/h)\right]
 \le \frac{\binom k2}{h}.
\]
In order to choose $h$, put $x=q_N(\eps)/b_{N,k}(\eps)$. By Bernoulli's inequality and \eqref{eq:pool} we have that
\[
 x(1-k\vartheta)\le x(1-\vartheta)^k\le q\le1 .
\]
Since $k\vartheta\le1/2$, we have $x\le2$ and hence $x\le q+2k\vartheta$. Combining the last two estimates with \eqref{eq:clique} gives
\begin{equation}\label{eq:balance}
 x-\pi_k\le \frac{\binom k2}{h}+(h+k)\vartheta .
\end{equation}

To balance the two terms in \eqref{eq:balance}, take $h=\lceil k/\sqrt\vartheta\rceil$. Since $\sqrt\vartheta\le1/2$, we have $h\ge k+1$ and
\[
 x-\pi_k
 \le \frac{k-1}{2}\sqrt\vartheta+k\sqrt\vartheta+(k+1)\vartheta
 \le 2k\sqrt\vartheta .
\]
For either class in \cref{thm:main}, it then suffices to take the supremum and to use the lower bound in \eqref{eq:lower} in order to obtain \eqref{eq:limit}.

\subsection{Representation by linear inequalities}\label{app:representation}

We first prove the finite assertion of \cref{thm:rep}. Given a representing linear program, write its objective as a cost to be minimized and take for $w(I)$ the minimum cost on $I$. Adding inequalities cannot decrease the cost and, by uniqueness of the optimizer, the cost stays the same if and only if the old optimizer satisfies the added inequalities, which proves \eqref{eq:level}.

Conversely, fix a pool of $h$ indices and a ranking with values $w(I)$ as in \eqref{eq:level}. We introduce a decision for each distinct pair $(w(I),F(I))$, accepting the labels outside $F(I)$, and prefer smaller values, with ties settled in a fixed order. The optimum for $T\subseteq[h]$ is $(w(T),F(T))$. Indeed, if the decision indexed by $I$ is feasible on $T$, then
\[
 w(T)\le w(I\cup T)=w(I).
\]
In case of equality, locality gives $F(T)=F(I\cup T)=F(I)$, which proves the assertion. The new decision accepts its own sample by construction and preserves all the omitted tests. Any further quantity preserved on successful restrictions can also be assigned to the pair. Indeed, if two sublists give the same pair, each is successful on their union, so the quantity has the same value on both. Furthermore, if $A$ is a smallest boundary of $T$, then $w(A)=w(T)$ and $F(A)=F(T)$. Thus, if every sublist has a boundary of size at most $k$, each distinct pair occurs on a subset of size at most $k$, and there are at most $\sum_{j=0}^{\min(k,h)}\binom hj$ such pairs.

Consider now any ordered optimization problem with $h$ possible scenario labels. With a fixed order of preference, repeating a constraint leaves both the feasible set and the preferred decision unchanged, hence at most $2^h$ decisions can be returned. We list the distinct decisions as $x^1,\ldots,x^D$ and put $A_{ia}=1$ if $x^a$ violates constraint $i$, and $A_{ia}=0$ otherwise. We would like to associate with $x^a$ the $a$th coordinate vector $e_a$ in $\R^D$. The inequality $\sum_a A_{ia}y_a\le0$ would give the correct test on these vectors but, on the nonnegative orthant, it may force entire coordinates to zero, which is incompatible with strict feasibility. This difficulty is avoided by means of a small modification.

We assign distinct weights $1<w_a<1+1/h$, with larger weights for more preferred decisions. For any set $S$ of observed labels, consider the linear program
\begin{equation}\label{eq:embedding}
 \max_{y\ge0}\ \sum_{a=1}^D w_a y_a,\qquad
 \sum_{a=1}^D y_a\le1,\qquad
 \sum_{a=1}^D (1+A_{ia})y_a\le1,\quad i\in S .
\end{equation}
Suppose that the original problem returns $x^{a_*}$. We next show that \eqref{eq:embedding} is strictly feasible, and that $e_{a_*}$ is its unique optimizer.

Strict feasibility follows by taking $y_a=1/(4D)$. To prove the second claim, write $u=1-\sum_a y_a$. For each sampled label, the total weight $y_a$ assigned to decisions violating that label is at most $u$, hence the mass $r$ assigned to all the infeasible decisions is at most $hu$. It follows that
\[
 w^\top y\le w_{a_*}(1-u)+r/h\le w_{a_*}-(w_{a_*}-1)u.
\]
At optimality $u=0$, since $e_{a_*}$ is feasible. Hence, $r=0$, and the strict order on the weights proves the claim. At $e_{a_*}$, the inequality associated with label $i$ reads $1+A_{ia_*}\le1$, which is the correct violation test. Since the construction uses one variable for each distinct decision, applying it to the catalogue of pairs above gives the asserted dimension bound and completes the finite part of the proof.

In the terminology of \cite{GMRS}, taking the most preferred feasible decision defines a concrete instance of abstract linear programming, and the representation theorem in \cite[Theorem~8]{GMRS} relates abstract problems to ordered sets of feasible decisions. Equation~\eqref{eq:embedding} gives a numerical linear program for such an ordered set, while retaining the constraint tests and strict feasibility.

We next prove \eqref{eq:lift}. Fix an ordered rule with $s_n\le k$ almost surely at every size. We approximate its sampling law by drawing a pool of $h\ge N$ observations and assigning mass $1/h$ to each index. Similar sampling arguments occur in \cite{CLGS,ZY}. Almost surely, the ordering and the support bound hold on every sublist of this pool, hence we may apply the finite construction, treating equal observations at distinct indices as separate labels. The resulting linear program satisfies the support bound also on lists with repeated labels. Indeed, repetitions of a label merely repeat an inequality. Since at most $k$ inequalities suffice to recover the optimum on the set of distinct labels, we only need to retain one occurrence of each of them.

For each such pool, the probability of drawing $N$ distinct indices \emph{and} obtaining a risk greater than $\eps$ in the linear program is bounded by $M^{\mplin}_{N,k}(\eps)$. On distinct indices this event is determined by the omitted tests, so no measurable choice of a representing program is needed. In fact, the sampled inequalities are all satisfied, while the remaining ones fail precisely at the indices rejected by the rule on the selected sublist, read in its original order. Moreover, conditional on any selection of distinct indices, the selected and the remaining lists are independent samples. Thus, conditional on drawing distinct indices and after averaging over the pool, the risk has the law of
\[
 \frac1h\sum_{i=N+1}^h \ind_{\{Z_i\notin\Gamma(S_N)\}}.
\]
By the law of large numbers, conditionally on $S_N$, this quantity converges almost surely to $V_N$, hence it eventually exceeds $\eps$ whenever $V_N>\eps$. Since the probability of drawing a repeated index is at most $\binom N2/h$, which tends to zero, Fatou's lemma gives $q_N(\eps)\le M^{\mplin}_{N,k}(\eps)$. Taking the supremum proves one inequality in \eqref{eq:lift}, and the reverse inequality follows by inclusion, which concludes the proof.

\section{Expected support complexity}\label{app:mean}

We prove \cref{thm:mean} by means of an example. Fix $p\in(\eps,1)$ and a sufficiently large target size $N$. The distribution described next is then used at every sample size $n$ at which we check the expectation constraint. An observation carries a uniform label in $[h]$ and three binary indicators. The first indicator, $I_{\rm t}$, records a \emph{trigger}, which rules out the first decision, whereas the second, $I_{\rm b}$, records a \emph{block}, which rules out all the intermediate decisions. The third indicator tells us whether the label is active, which is the case when $I_{\rm a}=1$. The four components are independent, with
\begin{equation}\label{eq:triggers}
 \Pp\{I_{\rm t}=1\}=\alpha=\frac{k e^2}{pN^2},\quad
 \Pp\{I_{\rm b}=0\}=(1-\alpha)e^{-2/N},\quad
 \Pp\{I_{\rm a}=1\}=p.
\end{equation}
For large $N$ these probabilities belong to $(0,1)$, and we choose $h$ so large that $p(1-N/h)>\eps$.

The first decision accepts an observation if $I_{\rm t}=0$. Next come decisions indexed by $J\subseteq[h]$ in increasing order of cardinality, with ties resolved in a fixed order. Decision $J$ accepts an observation if $I_{\rm b}=0$ and either $I_{\rm a}=0$ or the label belongs to $J$. The last decision accepts everything.

We next bound the expected support complexity. In the absence of a trigger the empty list suffices. If a trigger and a block both occur, then at most two observations force the last decision, since a single observation may serve both purposes. If, instead, a trigger occurs and there is no block, then the optimal $J$ consists of the observed active labels, and it is recovered from one triggering observation together with the observations carrying active labels. Since the probability of at least one trigger is $\tau_n=1-(1-\alpha)^n$, by independence we have that
\begin{align*}
 \Ee s_n
 &\le 2\tau_n+np\,\tau_n(1-\alpha)^n e^{-2n/N}\\
 &\le 2\tau_n+k(1-\alpha)^n (n/N)^2 e^{2-2n/N}\le k .
\end{align*}
The second inequality uses $\tau_n\le n\alpha$, and the last follows from $z^2e^{2-2z}\le1$ for $z\ge0$ and $k\ge2$. At size $N$, a trigger occurs and there is no block with probability $\tau_N(1-\alpha)^N e^{-2}$, and on this event the risk is at least $p(1-N/h)>\eps$. Hence,
\[
 \liminf_{N\to\infty} N\overline M_{N,k}(\eps)
 \ge \lim_{N\to\infty} N \tau_N(1-\alpha)^N e^{-2}=\frac{k}{p}.
\]
We finally let $p$ decrease to $\eps$, and we use the upper bound preceding \cref{thm:mean}. The finite representation \eqref{eq:embedding} preserves every support size, including the expected size at each $n$, hence the same limit holds for the linear programs.

\section{Proofs for scenario programs with discarded constraints}\label{app:discard}

\begin{proof}[Proof of \cref{prop:optremove}]
Rank the solutions $x_I=x(T_I)$ by cost, breaking ties as prescribed. Let $v_I$ count the violations on $T_I$ and order $w(I)=(\operatorname{rank}(x_I),v_I)$ lexicographically. Adding constraints satisfied by $x_I$ preserves both entries. Otherwise the rank increases or $x_I$ stays optimal with more violations, proving \eqref{eq:level}. For $x_I=x(T)$, the difference $v_{[n]}-v_I$ counts the omitted violations, as claimed.
\end{proof}

\begin{proof}[Proof of \cref{prop:tolerant}]
Fix a boundary $B$. Let $x^*$ be the solution on $B$ and let $F\subseteq B$ be the indices of the constraints it violates. Let $C$ consist of the indices in $B$ whose removal permits a strictly preferred solution with up to $r$ violations. By \cref{prop:optremove}, every index outside $F$ must belong to $C$, since otherwise it could be omitted from $B$. Thus $R=B\setminus C\subseteq F$. If $C$ is empty, $|B|\le r<\eta(d,r+1)$, as seen by considering $r+1$ disjoint $d$-element sets.

Let $C\ne\varnothing$ and $t=r+1$. For each $i\in C$, a better solution on $B\setminus\{i\}$ violates exactly $t$ constraints in $B$, including $i$. Removing any of these makes the solution admissible, so all $t$ indices lie in $C$ and the solution satisfies $R$.

Consider the family of minimal sets $E\subseteq C$ for which no decision preferred to $x^*$ satisfies all the constraints in $E\cup R$. Each $E$ is nonempty. For each $i\in C$ the $t$ indices found above form a cover, since the better solution must violate a constraint in each $E$. Conversely, deleting a cover from $C$ permits a better decision satisfying all the remaining constraints, since otherwise the remaining indices in $C$ would contain some $E$. Thus every cover has size at least $t$, and each index in $C$ belongs to some cover of size $t$.

Take a boundary of size at most $d$ for the problem on $E\cup R$ without discards. It must contain all of $E$, by minimality of $E$. Hence $|E|\le d$. Moreover, if $R\ne\varnothing$ and $E\cap F=\varnothing$, then $|E|\le d-1$. Indeed, $x^*$ satisfies $E$ and violates $R$, so the ordinary solution on $E\cup R$ is strictly less preferred than $x^*$. The boundary must therefore contain a member of $R$ as well.

Pad each $E$ to size $d$ with its own dummy points. This preserves the minimum cover size, since a dummy point in a cover can be replaced by any original member of its set. Take a subfamily on at most $\eta(d,t)$ points still requiring $t$ points to cover it. Every index in $C$ must occur in this subfamily, since otherwise we could drop it from a cover of size $t$ containing it. If $R\ne\varnothing$, at least $t-|F\cap C|$ members of the subfamily are disjoint from $F$, since $F\cap C$ and one point from each such member form a cover. Each of these members contains a distinct dummy point and $t-|F\cap C|\ge |R|$. Thus in either case the subfamily uses at least $|C|+|R|=|B|$ points.

For the second assertion, minimize $\sum_{j=1}^d x_j$ over $x\ge0$ with $r+1$ constraints $x_j\ge b_{ji}$ per coordinate and distinct thresholds in $(1,1+1/d)$. Without discards only the largest threshold per coordinate matters. With up to $r$ discards at least one constraint per coordinate remains, so the cost exceeds $d$. On any proper sublist some coordinate has at most $r$ constraints. Setting it to zero and the others to $1+1/d$ gives cost $(d-1)(1+1/d)<d$ with at most $r$ violations. Thus $s_N=d(r+1)$.
\end{proof}

\begin{proof}[Proof of \cref{prop:cascade}]
Run the cascade on $T_A$ and $T$ in parallel. As long as the shorter run accepts all the omitted observations, \eqref{eq:stableD} gives identical removals. The next two lists thus differ by the original omissions. Hence $A$ succeeds for the cascade if and only if $A\cap I_j\in\cW_j(T_{I_j})$ for every $j$. By \eqref{eq:B} this amounts to containing one of the unions in \eqref{eq:cascadeB}, proving upward closure and the boundary formula. If $A$ succeeds, \eqref{eq:trace} at each stage retains just the unions contained in $A$. Taking inclusion-minimal members gives \eqref{eq:trace} for the cascade.

For ordered stages fix one ranking $w_{j,T}$ per stage on all sublists of $T$. Rank a sublist lexicographically by the successive ranks of the lists used in its run. For nested sublists, equal ranks at the preceding stages imply identical removals by \eqref{eq:level} and \eqref{eq:stableD}. The next lists are thus nested, so the first unequal rank increases. Equality throughout is equivalent to success at every stage.
\end{proof}

For fully supported stages, rank lists shorter than $d$ by length below all others. On such lists reject everything and remove the entire list if another stage follows. For complete removals, the union in \eqref{eq:cascadeB} is the unique boundary of the certified set of \cite{RPM}, by \cite[Proposition~B.2]{CalB}. Almost surely each test accepts a fresh observation if and only if adding it preserves this boundary.

\begin{example}[Testing only the last solution]\label{ex:lastonly}
Minimize $t$ over $(x,t)\in\R\times[0,\infty)$ subject to $w_i|x-a_i|\le t$. Let $a$ be uniform on $(-20,20)$ and $w$ independently take values $1$ and $3$ with equal probabilities. For at least two observations, the intervals $[a_i-t/w_i,a_i+t/w_i]$ first intersect at $t=\max_{i<j}|a_i-a_j|/(1/w_i+1/w_j)$. Almost surely the unique maximizing pair gives both supports.

Take five observations of weight one at $-18,2,4,10,16$. Removing the two extremes gives $(x,t)=(6,4)$, which accepts both $z=(6,3)$ and $z'=(5,3)$ in the notation $(a,w)$. Add $z$ to the five observations. The first solution is now $(0,18)$, supported by $(-18,1)$ and $z$. Their removal gives $(9,7)$, which rejects $z'$ since $3|9-5|>7$. Thus, on appending $z,z'$ in this order, the first five observations are successful and the first six fail. All four maximizing pairs are unique and the tests are strict, so upward closure fails with positive probability.
\end{example}

\begin{proof}[Proof of \cref{cor:A}]
For $n\ge r+2$, independently delete a uniformly chosen index in $[n]$. Let $W$ be the resulting risk and $E$ the event that the new decision accepts the deleted observation. If the index was retained and lies outside $C_r(S_n)$, the decision is unchanged, so $E$ occurs and $W=V_n$. Hence, for every bounded nonnegative Borel function $f$,
\[
 \Ee\!\left[\left(1-\frac{r+|C_r(S_n)|}{n}\right)f(V_n)\right]
 \le \Ee[\ind_E f(W)]
 =\Ee[(1-V_{n-1})f(V_{n-1})].
\]
Indeed, conditional on the index and the reduced sample, $E$ has probability $1-W$.

Taking $f=1$ at $n=N+1$ gives \eqref{eq:Amean}. Write $q_n=q_n(\eps)$. Since $t\ge k$ and $|C_r(S_{t+1})|\le\zeta$ almost surely, \eqref{eq:Amean} and Markov's inequality give $q_t\le\theta$. For each $n$ in the stated range, $r+|C_r(S_n)|\le k$ almost surely. Taking $f$ to be the indicators of $(\eps,1]$ and $[0,\eps]$ in turn and using $c_{n-1}/c_n=1-k/n$, we obtain
\[
 \frac{q_n}{c_n}\le(1-\eps)\frac{q_{n-1}}{c_{n-1}},\qquad
 \frac{1-q_n}{c_n}\le\frac{1-q_{n-1}}{c_{n-1}}.
\]
Iterate the first inequality for $N\ge t$ and the second for $N\le t$ to obtain \eqref{eq:A}.
\end{proof}

\section*{Statements and Declarations}

\noindent\textbf{Funding.} This research received no specific funding.

\smallskip
\noindent\textbf{Competing interests.} The author declares no competing interests.

\smallskip
\noindent\textbf{Use of generative artificial intelligence.} OpenAI's ChatGPT and Anthropic's Claude were used as assistants for literature searches, for developing and checking mathematical arguments and numerical examples, and for revising the text. 
All statements, proofs and numerical values were verified by the author, who takes full responsibility for the content of the manuscript. No AI tool is credited with authorship.

\end{document}